\documentclass[reqno]{amsart}

\usepackage[a4paper, margin=1.4in]{geometry}
\usepackage[utf8]{inputenc}
\usepackage[T1]{fontenc}
\usepackage{lmodern}
\usepackage{xspace}

\usepackage{amssymb}
\usepackage{float}
\usepackage{mathrsfs}
\usepackage{booktabs}

\usepackage[dvipsnames]{xcolor}
\usepackage[shortlabels,inline]{enumitem}
\usepackage{needspace}
\usepackage{tikz-cd}
\usepackage{xspace}
\usepackage{comment}
\usetikzlibrary{decorations.pathmorphing}
\usetikzlibrary{decorations.markings}
\usetikzlibrary{decorations.pathreplacing}
\usetikzlibrary{arrows.meta}
\usetikzlibrary{calc,positioning}

\newcommand{\bibsortkey}[1]{}

\usepackage[numbers]{natbib}
\usepackage{hyperref}
\hypersetup{linktoc=all,colorlinks=true,allcolors=Blue,breaklinks=true}
\usepackage[capitalize,noabbrev]{cleveref}

\newcounter{dummyitem}
\makeatletter
\newcommand\myitem[1][]{\item[#1]\refstepcounter{dummyitem}\def\@currentlabel{#1}}

\patchcmd{\@setaddresses}{\indent}{\noindent}{}{}
\patchcmd{\@setaddresses}{\indent}{\noindent}{}{}
\patchcmd{\@setaddresses}{\indent}{\noindent}{}{}
\patchcmd{\@setaddresses}{\indent}{\noindent}{}{}
\makeatother

\DeclareRobustCommand{\SkipTocEntry}[5]{} 

\setlist[enumerate,1]{label={\upshape(\arabic*)},
ref=\thetheorem(\arabic*)}

\makeatletter
\newcommand{\itemlabel}[1]{\protected@edef\@currentlabel{{(\arabic{enumi})}}\oldlabel{#1}}

\newcommand\crefenumtype{} 
\SetEnumitemKey{cref}{%
  before={\def\crefenumtype{#1}%
  \let\oldlabel\label
  \renewcommand{\label}[2][]{%
    \ifx\crefenumtype\empty
      \oldlabel{####2}%
    \else
      \oldlabel[\crefenumtype]{####2}%
      \itemlabel{####2@item}%
    \fi}%
  }%
}

\newcommand{\tref}[1]{\ref{#1@item}}

\DeclareMathAlphabet{\dutchcal}{U}{dutchcal}{m}{n}
\DeclareMathAlphabet{\dutchbcal}{U}{dutchcal}{b}{n}

\newtheorem{lemma}{Lemma}[section]
\newtheorem{theorem}[lemma]{Theorem}
\newtheorem{proposition}[lemma]{Proposition}
\newtheorem{corollary}[lemma]{Corollary}

\newtheorem{*lemma}[lemma]{*Lemma}
\newtheorem{*theorem}[lemma]{*Theorem}
\newtheorem{*proposition}[lemma]{*Proposition}
\newtheorem{*corollary}[lemma]{*Corollary}
\theoremstyle{definition}
\newtheorem{definition}[lemma]{Definition}
\newtheorem{remark}[lemma]{Remark}
\newtheorem{example}[lemma]{Example}

\newcommand{\defOp}[3][\mathrm]{%
  \newcommand{#2}{\mathop{#1{#3}}\nolimits}%
}
\newcommand{\defOrd}[3][\mathrm]{%
  \newcommand{#2}{\ensuremath{\mathord{#1{#3}}}}%
}

\defOrd{\down}{\downarrow}
\defOrd{\up}{\uparrow}
\let\diamond\lozenge

\let\O\relax
\defOrd[\mathcal]{\O}{O}
\defOrd[\mathcal]{\C}{C}
\defOrd[\dutchbcal]{\s}{s}
\defOrd{\e}{\varepsilon}
\let\i\relax
\defOrd{\i}{\alpha}
\let\P\relax
\defOrd[\mathcal]{\P}{P}
\defOrd[\dutchbcal]{\at}{at}
\defOrd[\dutchbcal]{\pt}{pt}
\defOrd[\mathcal]{\D}{D}
\defOrd[\mathcal]{\B}{B}
\defOrd[\mathcal]{\F}{F}
\let\t\relax
\defOrd[\dutchbcal]{\t}{t}
\defOrd[\mathcal]{\Sat}{S}
\defOrd[\mathcal]{\LC}{LC}
\defOrd[\mathcal]{\SK}{SK}

\defOrd[\mathsf]{\CoFin}{CoFin}

\let\int\relax
\defOp{\cl}{cl}
\defOp[\mathsf]{\op}{op}
\defOp[\mathsf]{\spec}{spec}
\defOp{\intr}{int}
\defOrd[\mathrm]{\id}{id}

\newcommand{\cat}[1]{\mathbf{#1}}

\newcommand{\func}[1]{\mathcal{#1}}
\NewDocumentCommand{\defCat}{O{} O{\cat} m m}{%
  \newcommand{#3}{\ensuremath{\mathop{#2{#4}_{#1}}\nolimits}\xspace}%
}

\defCat{\Top}{Top}
\defCat{\Sob}{Sob}
\defCat{\JSob}{JSob}
\defCat{\LJSob}{LJSob}
\defCat{\Frm}{Frm}
\defCat{\SFrm}{SFrm}
\defCat{\SLat}{SLat}
\defCat{\MT}{MT}
\defCat{\SMT}{SMT}
\defCat{\BMT}{BMT}
\defCat{\SBMT}{SBMT}
\defCat{\BiFrm}{BiFrm}
\defCat{\SBiFrm}{SBiFrm}
\defCat{\BiTop}{BiTop}
\defCat{\BiSob}{BiSob}
\defCat{\CBool}{CBool}
\defCat[\delta]{\TopIso}{Top}
\defCat{\DiscTop}{DiscTop}
\defCat{\DiscMT}{DiscMT}
\defCat{\DiscSMT}{SDiscMT}
\defCat{\DiscBMT}{DiscBMT}
\defCat[\delta]{\MTd}{MT}
\defCat[i]{\MTdi}{MT}
\defCat[\at_i]{\MTaTi}{MT}
\defCat[i]{\SMTdi}{SMT}
\defCat[\delta]{\SMTd}{SMT}
\newcommand{\STiMT}[1][i]{\mathbf{ST}_{#1}\mathbf{MT}}

\newcommand{\TiMT}[1][i]{\mathbf{T}_{#1}\mathbf{MT}}
\newcommand{\KMTTi}[1][i]{\mathbf{T}_0\mathbf{MT}_{{{#1}}}}
\newcommand{\TiTop}[1][i]{\mathbf{T}_{#1}\mathbf{Top}}

\newcommand{\TopTi}[1][i]{\mathbf{Top}_{{#1}}}
\newcommand{\SobTi}[1][i]{\mathbf{Sob}_{{#1}}}

\newcommand{\FrmTi}[1][i]{\mathbf{Frm}_{{#1}}}
\newcommand{\SFrmTi}[1][i]{\mathbf{SFrm}_{{#1}}}
\newcommand{\TiSFrm}[1][i]{\mathbf{S}_{#1}\mathbf{Frm}_{{#1}}}

\usepackage{stmaryrd}

\DeclareMathOperator{\iso}{iso}

\tikzcdset{full/.style={hook, RoyalBlue, "\textrm{\upshape\tiny full}" description}}
\tikzcdset{wide/.style={hook, Orange, "\textrm{\upshape\tiny wide}" description}}
\tikzcdset{refl/.style={hook, DarkOrchid, "\textrm{\upshape\tiny refl}" description}}
\tikzcdset{corefl/.style={hook, DarkOrchid, "\textrm{\upshape\tiny corefl}" description}}
\tikzcdset{(co)refl/.style={hook, DarkOrchid, "\textrm{\tiny (co)refl}" description}}
\tikzcdset{full'/.style={hook', RoyalBlue, "\textrm{\upshape\tiny full}" description}}
\tikzcdset{wide'/.style={hook', Orange, "\textrm{\upshape\tiny wide}" description}}
\tikzcdset{refl'/.style={hook', DarkOrchid, "\textrm{\upshape\tiny refl}" description}}
\tikzcdset{corefl'/.style={hook', DarkOrchid, "\textrm{\upshape\tiny corefl}" description}}
\tikzcdset{dequiv/.style={<->,"\cong"}}
\tikzcdset{dequiv'/.style={<->,"\cong"'}}
\tikzcdset{equiv/.style={<->,"\equiv"}}
\tikzcdset{equiv'/.style={<->,"\equiv"'}}
\newcommand{\ardual}[5]{\ar[#1, shift left=3pt, "#2"]\ar[#1, shift right=3pt, "#3"', <-]}

\title{Describing coreflections arising from lower separation axioms pointfreely}
\author{G. Bezhanishvili}
\author{S. D.\ Melzer}
\author{R. Raviprakash}
\author{A. L. Suarez}

\address{New Mexico State University, USA}
\email{guram [at] nmsu [dot] edu}
\address{Sun Yat-sen University, China}
\email{melzer [at] sysu [dot] edu [dot] cn}
\address{University of the Western Cape, South Africa}
\email{rangeetha717 [at] gmail [dot] com}
\address{Hunan University, China}
\email{annalaurasuarez993 [at] gmail [dot] com}


\begin{document}

\begin{abstract}
In pointfree topology, there is a classic dual equivalence between sober spaces and spatial frames. Banaschewski and Pultr showed that it can be adjusted to obtain a dual equivalence between $T_D$-spaces and $T_D$-spatial frames, and Maruyama did the same for $T_1$-spaces. In both cases, it is required to restrict attention to those continuous maps that preserve $T_i$-points for $i=D,1$. Our goal in this paper is threefold. Firstly, we show that Banaschewski--Pultr and Murayama dualities restrict to yield a duality between $T_2$-spaces and $T_2$-spatial frames. Secondly, we show that  these dualities can be obtained from the classic dual equivalence in pointfree topology mentioned above. This is done by utilizing the notion of Jacobson space from algebraic geometry and further refining it to that of locally Jacobson space. Indeed, we prove that $T_1$-spaces are equivalent to Jacobson sober spaces and $T_D$-spaces to locally Jacobson sober spaces, thus providing a new perspective on Banaschewski--Pultr and Murayama dualities. Lastly, we provide a uniform pointfree description of the three resulting coreflections into $T_i$-spaces, for $i=D,1,2$, as well as add the $T_0$-coreflection to the above picture. This is done by constructing the corresponding $T_i$-reflections of MT-algebras---complete boolean algebras equipped with an interior operator. For this purpose, we introduce the construction of discretization, which is a pointfree analog of extracting isolated points from a topological space. Composing the resulting reflections with the spatialization yields the $T_i$-spatial reflections of MT-algebras, from which we recover the $T_i$-spatial reflections of frames for $i = D,1,2$.
\end{abstract}

\maketitle

\tableofcontents

\section{Introduction}

In pointfree topology, there is a 
classic dual adjunction between topological spaces and frames, which assigns to each space its frame of opens and to each frame its spectrum of prime elements, yielding 
a duality between 
sober spaces and spatial frames \cite{DP66}. 
Banaschewski and Pultr \cite{BP10} 
modified
the spectrum of a frame by restricting it to covered primes to obtain a duality between $T_D$-spaces and $T_D$-spatial frames (that is, frames isomorphic to the opens of a $T_D$-space). Maruyama \cite{Mar20} 
did the same by restricting the spectrum to coatoms and obtained a duality between $T_1$-spaces and $T_1$-spatial frames. For earlier results in this direction we refer to \cite{Fau94,PT01}. 

We extend this approach to $T_2$-spaces using the $T_2$-primes of \cref{def:t2-prime}. 
Since every $T_2$-space is sober, 
the duality between $T_2$-spaces and $T_2$-spatial frames already follows by restricting the classic duality
(see \cref{prop:t2-phi-unit,t2-duality}). 
The advantage of modifying the adjunction is that we also obtain a $T_2$-spatial reflection of arbitrary frames, analogous to the
$T_D$- and $T_1$- spatial reflections (see \cref{c: td and t1 spatial reflection for frames,c: t2 spatial reflection for frames}).  In each case, we work with frame homomorphisms whose right adjoint preserves the corresponding prime elements.

On the space side, these reflections give rise to coreflections of sober spaces. Let $X$ be a topological space. For $i \in \{D,1,2\}$, let $T_i X$ denote the subspace of $T_i$-points of $X$ (see \cref{def:ti-points}). The $T_D$-points are the locally closed points, the $T_1$-points are the closed points, and the $T_2$-points are those that can be separated from every other point by disjoint open neighborhoods. We call a continuous map a $T_i$-map if it sends $T_i$-points to $T_i$-points. In the category of sober spaces and $T_i$-maps, the corresponding coreflection sends $X$ to the soberification of $T_i X$. 

To recognize the image of these coreflections, we utilize the notion of  
Jacobson space in algebraic geometry \cite{GD71}. These are the spaces whose open sets are determined by the closed points they contain. Thus, one can pass to the subspace of closed points without changing the frame of opens. The extraction of closed points recovers any $T_1$-space from its soberification. For $T_D$-spaces the same holds by replacing closed points with locally closed points. 
We give a uniform pointfree description of these coreflections and their $T_0$ and $T_2$ analogs.

For $i=1$, the coreflective subcategory consists of the Jacobson sober spaces. For $i = D$, it consists of the locally Jacobson sober spaces (see \cref{def: J and locally J}). A space $X$ is Jacobson iff the restriction map from the frame of opens of $X$ to that of its subspace of closed points is an isomorphism. Replacing closed points by locally closed points gives the corresponding characterization of locally Jacobson spaces (see \cref{char-Jacobson-sober}).
We show that the soberification and passage to locally closed points gives an equivalence between $T_D$-spaces and locally Jacobson sober spaces with $T_D$-maps. Similarly, soberification and passage to closed points give an equivalence between $T_1$-spaces and Jacobson sober spaces with $T_1$-maps (see \cref{jacobson-adjunction}).
With the above restrictions on morphisms, the classical duality restricts to dualities between locally Jacobson sober spaces and $T_D$-spatial frames, and between Jacobson sober spaces and $T_1$-spatial frames. Composing these dualities with the two equivalences gives an alternative proof of the Banaschewski--Pultr and Maruyama dualities.

We then generalize these coreflections of sober spaces to coreflections of all topological spaces. Here we can take $T_i X$ itself and also bring the $T_0$-coreflection into the fold (see \cref{ti-coreflection}). A $T_0$-point is a point that is topologically distinguishable from every other point. 
For $i \in \{0,D,1,2\}$, the subspace $T_i X$ is the largest $T_i$-subspace of $X$ whose inclusion is a $T_i$-map. In fact, every $T_i$-map from a $T_i$-space to $X$ factors uniquely through this inclusion. Thus, $X \mapsto T_i X$ gives a coreflection onto $T_i$-spaces in the category of topological spaces and $T_i$-maps (see \cref{ti-coreflection}). For $i =D$, this extends the $T_D$-coreflection of $T_0$-spaces and $T_D$-maps 
obtained by Banaschewski and Pultr \cite{BP10}.

We emphasize that the restriction on maps is essential. None of these four subcategories of spaces is coreflective in the category of all topological spaces and continuous maps. Indeed, a coreflective subcategory is closed under quotients, but a quotient of a $T_i$-space need not be $T_i$. By comparison,
the known
$T_i$-reflections for $i \in \{0,1,2\}$ require no strengthening of continuity
\cite[Sec.~8.3]{Her68}. (There is no such $T_D$-reflection since $T_D$-spaces are not closed under products.)

To describe all four coreflections pointfreely we need more information than is provided by the frame of opens.
We therefore use the more expressive formalism of McKinsey--Tarski algebras, or simply MT-algebras \cite{BR23}, which are complete boolean algebras equipped with an interior operator. 
The key observation is that each $T_i X$ can be obtained by taking the isolated points in a suitable modification of the topology on $X$ and giving them the subspace topology of the original space. For example, the Skula topology has the locally closed sets as a basis \cite{Sku69} (see also \cite{sim80}), so its isolated points are precisely the $T_D$-points. Applying the Skula construction to the Alexandroff topology of saturated sets \cite{Ale37} (see also \cite[Sec.~4.2.2]{GL13}) gives the $T_0$-points in the same way. The isolated points in the companion topology (the topology generated by closed sets) \cite{Sal84} are precisely the $T_1$-points. Taking the companion topology of the $\theta$-topology, introduced in the study of $H$-closed spaces \cite{Vel66}, gives the $T_2$-points, since these are precisely the closed points of the $\theta$-topology. 

We introduce \emph{discretization} of an MT-algebra (see \cref{def: MT discretization}) as the pointfree analog of passing to the subspace of isolated points, the largest open discrete subspace of a space (see \cite{AG16}). For an MT-algebra $M$, let $\delta_M$ be the largest element such that every element below it is open. The discretization of $M$ is the relativization $M_{\delta_M} = \{a \in M \mid a \leq \delta_M\}$. This gives a reflection onto discrete MT-algebras for open-discrete MT-morphisms (see \cref{t: delta is reflector}). 

For $i \in \{0,D,1,2\}$, we apply the construction of discretization
after replacing the frame of opens of $M$ by the subframe generated by its $T_i$-elements. For example, the $T_D$-elements of an MT-algebra are its locally closed elements, just as in the construction of the Skula topology. We denote the resulting element by $\delta_i$. Taking the relativization of the \emph{original} MT-algebra to $\delta_i$ yields the $T_i$-reflection for MT-algebras (see \cref{t: ti reflective of mti}).
For the powerset MT-algebra $\P X$ of a space $X$, we have $\delta_i = T_i X$. 
Consequently, in the spatial case, these describe the $T_i$-coreflections of topological spaces described above. 

Finally, we show how to recover the $T_i$-spatial reflections of frames for $i \in \{D,1,2\}$. An MT-algebra is $T_i$-spatial if it is isomorphic to $\P X$ for some $T_i$-space $X$. We prove that this is equivalent to being a spatial $T_i$-algebra (see \cref{p: ti and spatiality}). It follows that the $T_i$-spatial reflection of an MT-algebra is obtained by first taking the $T_i$-reflection and then applying spatialization. 
For a $T_0$-algebra $M$, the space of $T_i$-atoms is naturally homeomorphic to the $T_i$-spectrum of its frame of opens (see \cite[Thm.~5.5]{BR+25} for $i = D$ and \cref{l: td atoms and covered primes,p: theta restrict and corestrict to 1 and 2}). 
Consequently, the frame of opens of the $T_i$-spatial reflection of $M$ is naturally isomorphic to the $T_i$-spatial reflection of its frame of opens (see \cref{p: thetai is nat iso}). 
In fact, these natural isomorphisms are compatible with the units and counits of the corresponding adjunctions, that is, they are part of a morphism of adjunctions in the sense of \cite{KS74} (see \cref{thm:mates}).
Thus, the passage to MT-algebras allows us to separate the role of the separation axiom from that of spatiality in the construction of $T_i$-spatial reflections of frames.

\section{Spatial reflections of frames}\label{sec: sp ref frm}

\subsection{Spatialization} \label{sec:spatialization}

The classical adjunction between topological spaces and frames has its origins in the dissertation of S.~Papert \cite{Pap60} and was further developed by Dowker and D.~Papert \cite{DP66}.
For a topological space $X$, let $\Omega X$ denote its frame of open sets, and for a continuous map $f\colon X\to Y$, let $\Omega f=f^{-1}\colon\Omega Y\to\Omega X$.
For a frame $L$, recall that an element $p \ne 1$ is \emph{prime} if $a\wedge b\leq p$ implies $a\leq p$ or $b\leq p$.
Let $\spec L$ be the set of prime elements of $L$, topologized by the sets 
\[
\varphi(a)=\{p\in\spec L\mid a\nleq p\},\]
where $a\in L$.
If $h\colon L\to L'$ is a frame homomorphism with right adjoint $h_* \colon L' \to L$ given~by 
\[
h_*(b) = \bigvee \{ a \in L \mid h(a) \le b \},
\] 
then $p\mapsto h_*(p)$ defines a continuous map $\spec h \colon \spec L'\to\spec L$.

These assignments yield the usual adjunction between the category $\Top$\label{def:Top} of topological spaces and continuous maps and the category $\Frm$\label{def:Frm} of frames and frame homomorphisms (see, e.g., \cite[Ch.~2]{PP12}).
Its units 
are given by $\varphi \colon L\to\Omega\spec L$ and $\varepsilon \colon X\to\spec\Omega X$, where $\varepsilon(x)=X\setminus\cl\{x\}$.
Recall that a frame $L$ is \emph{spatial} if it is isomorphic to the frame of opens of a topological space (equivalently, if $\varphi$ is an isomorphism).
A space $X$ is \emph{sober} if every irreducible closed set is the closure of a unique singleton (equivalently, if $\varepsilon$ is a homeomorphism).
Thus, the adjunction restricts to a dual equivalence between the category $\Sob$\label{def:Sob} of sober spaces and the category $\SFrm$\label{def:SFrm} of spatial frames.

\begin{theorem}[\cite{DP66}]\label{thm:DP}    
The functors $\spec$ and $\Omega$ yield a dual adjunction between $\Frm$ and $\Top$. Its units are given by $\varphi \colon L \to \Omega \spec L$ and $\varepsilon  \colon X \to \spec \Omega X$. This dual adjunction restricts to a dual equivalence between $\SFrm$ and $\Sob$.
\end{theorem}

\begin{remark} \label{rem:soberification}
Composing $\spec$ and $\Omega$ yields the \emph{soberification} functor $$\s := {\spec} \Omega \colon \Top \to \Sob,$$ which is left adjoint to the inclusion functor $\Sob \hookrightarrow \Top$. The other composition yields the \emph{spatialization} functor $$\Omega \spec \colon \Frm \to \SFrm,$$ which is left adjoint to the inclusion functor $\SFrm \hookrightarrow \Frm$. Thus,  $\Sob$ is a reflective subcategory of $\Top$ and $\SFrm$ is a reflective subcategory of $\Frm$. (We follow standard practice in assuming that reflective and coreflective subcategories are full; see, e.g., \cite[Def.~4.5.12]{Rie16}.) 
\end{remark}

\begin{figure}[H]
\centering    
\begin{tikzcd}[sep=large]
\Top \ardual{r}{\Omega}{\spec}{\varepsilon}{\varphi} & \Frm \\
\Sob \ar[r, <->, "\cong"] \ar[u, refl] & \SFrm \ar[u,refl]
\end{tikzcd}
\caption{The classic adjunction between topological spaces and frames and its restriction to a duality between sober spaces and spatial frames, yielding the soberification of spaces and the spatialization of frames.}
\label{fig:spatialization}
\end{figure}
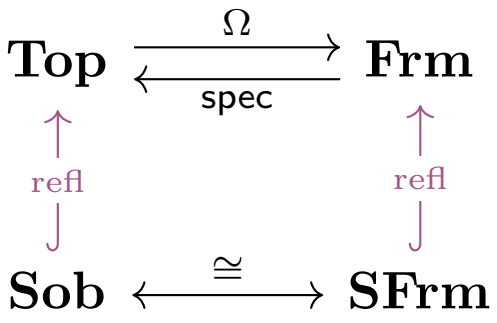

The situation is summarized in \cref{fig:spatialization}, where given categories $\cat{A}$ and $\cat{B}$,
\begin{itemize}
\item $\cat A^{\op}$ denotes the opposite category of $\cat A$;
\item 
\begin{tikzcd}[cramped,column sep=large]
\cat{A} \ardual{r}{\func F}{\func G}{\eta}{\theta} & \cat{B}
\end{tikzcd}
denotes that $\func F$ and $\func G$ form a dual adjunction;
\item 
\begin{tikzcd}[cramped,column sep=large]
\cat{A} \ar[r, dequiv] & \cat{B}
\end{tikzcd}
denotes that $\cat{A}$ and $\cat{B}$ are dually equivalent;
\item
\begin{tikzcd}[cramped,column sep=large]
\cat{A} \ar[r, refl] & \cat{B}
\end{tikzcd}
denotes that $\cat{A}$ is a reflective subcategory of $\cat{B}$.
\end{itemize}

\subsection{\texorpdfstring{$T_D$}{Td}-spatial and \texorpdfstring{$T_1$}{T1}-spatial reflections}

The above result does not directly restrict to $T_D$-spaces and $T_1$-spaces since these need not be sober. Nevertheless, Banaschewski and Pultr \cite{BP10} obtained a similar duality for $T_D$-spaces by restricting the spectrum to covered primes, while Maruyama \cite{Mar20} obtained the same 
for $T_1$-spaces by restricting the spectrum to coatoms (for earlier results in this direction we refer to \cite{Fau94} and \cite[3.4--3.6]{PT01}).
Since the two dualities are similar,
we present them together.
Recall that an element $a$ of a poset is \emph{covered} if there is $b>a$ such that $a\leq c\leq b$ implies $c\in\{a,b\}$.

\begin{definition} \label{def:t1-prime}
Let $L$ be a frame.
A prime $p\in L$ is a \emph{$T_D$-prime} if it is covered, and a \emph{$T_1$-prime} if it is a coatom (i.e., covered by the top element $1$).
For $i\in\{D,1\}$, let $\spec_iL$ be the subspace of $\spec L$ consisting of the $T_i$-primes.
\end{definition}

For $i\in\{D,1\}$ and $a\in L$, put
\[
\varphi_i(a):=\varphi(a)\cap\spec_iL = \{p \in \spec_i L \mid a \nleq p\}.
\]
It is straightforward to see that $\varphi_i\colon L\to\Omega\spec_iL$ is an onto frame homomorphism (see, e.g., \cite[3.3]{BP10} for the $T_D$ case).
Moreover, $\spec_DL$ is a $T_D$-space by \cite[Prop.~3.3.2]{BP10}. Furthermore, $\spec_1L$ is a $T_1$-space since distinct coatoms are incomparable, and hence $\spec_1L\setminus\{p\}=\varphi_1(p)$ for each $p\in\spec_1L$.

\begin{definition}
Let $i\in\{D,1\}$.
\begin{enumerate}[cref=definition]
\item A frame homomorphism $h\colon L\to L'$ is a \emph{$T_i$-morphism} if its right adjoint $h_*$ maps $T_i$-primes of $L'$ to $T_i$-primes of $L$.
\item Let $\FrmTi[i]$ be the wide subcategory of $\Frm$ consisting of the $T_i$-morphisms.\label{def:FrmTi-D,1}
\item A frame is \emph{$T_i$-spatial} if it is isomorphic to the frame of opens of a $T_i$-space.
\item Let $\TiSFrm[i]$ 
be the full subcategory of $\FrmTi[i]$ consisting of the $T_i$-spatial frames.\label{def:TiSFrm-D,1}
\end{enumerate}
\end{definition}

The definition of $T_i$-morphism ensures that $\spec_i$ 
yields a functor on $\FrmTi[i]$, where $\spec_i(h)(p)=h_*(p)$.

\begin{remark}
For $i=D$, the $T_D$-morphisms are 
called
``$D$-homomorphisms'' in \cite{BP10}.
For $i=1$, Maruyama \cite{Mar20} introduces the spectrum of maximal principal ideals and calls frame homomorphims which pull back maximal principal ideals to maximal principal ideals ``$m$-homomorphisms.'' 
The correspondence $p\mapsto\down p$ identifies $\spec_1L$ with
Maruyama's maximal spectrum
and the $T_1$-morphisms with $m$-homomorphisms.

\end{remark}

We next describe the adjunctions between $\Frm_i$ and the categories of $T_i$-spaces for $i \in \{D,1\}$.

\begin{definition} \label{def:TiTop-D,1}
For $i\in\{D,1\}$, let $\TiTop[i]$ denote the category of $T_i$-spaces and continuous maps.
\end{definition}

For a continuous map $f \colon X \to Y$, the assignment $f \mapsto \Omega f$ yields a $T_D$-morphism if $X$ and $Y$ are $T_D$-spaces by \cite[3.2]{BP10}, and a $T_1$-morphism if $X$ and $Y$ are $T_1$-spaces by \cite[Prop.~2.7]{Mar20}.

\begin{proposition}
\leavevmode
\begin{enumerate}
\item {\upshape \cite[3.5]{BP10}} If $X$ is a $T_D$-space, then $\varepsilon\colon X\to\spec\Omega X$ corestricts to a homeomorphism $\varepsilon_D \colon X\to\spec_D\Omega X$.
\item {\upshape \cite[Thm.~4.6]{Mar20}} If $X$ is a $T_1$-space, then $\varepsilon\colon X\to\spec\Omega X$ corestricts to a homeomorphism $\varepsilon_1\colon X\to\spec_1\Omega X$. 
\end{enumerate}
\end{proposition}

We thus arrive at 
the following result (see  \cite[Prop.~3.5.1]{BP10} and \cite[Thm.~4.3]{Mar20}).

\begin{theorem}[\bfseries $T_i$-adjunction]\label{p: t1 and td adj frames}
For $i\in\{D,1\}$, the functors $\spec_i$ and $\Omega$ yield a dual adjunction between $\FrmTi[i]$ and $\TiTop[i]$.
Its units are given by $\varphi_i \colon L\to\Omega\spec_iL$ and $\varepsilon_i \colon X\to\spec_i\Omega X$. 
\label{ti-adjunction}
\end{theorem}

\begin{remark}
\leavevmode
\begin{enumerate}
\item The units $\varepsilon_i$ in the above theorem are always homeomorphisms, unlike the unit $\varepsilon$ in \cref{thm:DP}.
\item The $T_1$-adjunction 
cannot be obtained by restricting the $T_D$-adjunction because $\FrmTi[1]$ is not 
a subcategory of $\FrmTi[D]$. To see this, let
$L$ be the frame  $$0<\cdots<a_3<a_2<a_1<1$$ and $3$ be the three-element frame $0<a<1$. Define $h\colon  L\to 3$ by $h(0)=0$, $h(1)=1$, and $h(a_n)=a$ for each $n$. Then $h$ is a $T_1$-morphism since $a$ is the unique coatom of $3$ and $h_*(a)=a_1$ is a coatom of $L$. However, $0$ is a $T_D$-prime of $3$, while $h_*(0)=0$ is not a $T_D$-prime of $L$. Thus, $h$ is not a $T_D$-morphism. \label{rem:Frm1-not-subcategory}
\end{enumerate}
\end{remark}

\begin{remark}
\leavevmode
\begin{enumerate}[cref=remark]
\item \label{rem:maruyama}
In \cite[Thm.~4.3]{Mar20}, the $T_1$-adjunction is stated for arbitrary topological spaces and ``$m$-continuous maps'' (continuous maps $f \colon X\to Y$ such that $\Omega f$ is a $T_1$-morphism).
However, the dual adjunction between $\TiTop$ and $\Frm_i$ does not extend to this larger category.
If such an adjunction existed, for each topological space $X$ the identity on $\Omega X$ would correspond to some continuous map $X\to\spec_1\Omega X$.
Now, let $X = \mathbb R$ with the right order topology (see, e.g., \cite[Ex.~50]{SS78}), i.e., $\Omega X =\{(a, \infty) \mid a \in \mathbb R\} \cup \{\varnothing, X\}$. Then 
$\spec_1 \Omega X = \varnothing$.
Thus, no map $X \to\spec_1\Omega X$ corresponding to $\id_{\Omega X}$ exists, and hence $\spec_1$ and $\Omega$ cannot form the claimed adjunction on arbitrary spaces.
This is also where the map constructed in the proof of \cite[Thm.~4.3]{Mar20} fails to be well defined. 
Since $X$ is $T_0$, this example also shows that the adjunction cannot be extended even to the category of $T_0$-spaces and $m$-continuous maps.

\item
The same argument shows that the $T_D$-adjunction does not extend to the category of topological spaces and continuous maps $f : X \to Y$ such that $\Omega f$ is a $T_D$-morphism (note that in the above example, $\spec_D \Omega X = \varnothing$). 
\end{enumerate}
\end{remark}

Since $\varepsilon_i\colon X\to\spec_i\Omega X$ is a homeomorphism for every $T_i$-space $X$, and  $\varphi_i\colon L\to\Omega\spec_iL$ is an isomorphism precisely when $L$ is $T_i$-spatial (see \cite[3.5.2]{BP10} for $i=D$ and \cite[Thm.~4.6]{Mar20} for $i=1$), the $T_i$-adjunctions of \cref{ti-adjunction} restrict to yield the following: 

\begin{corollary}\label{BP-duality}
\leavevmode
\begin{enumerate}
\item \emph{({\bfseries Banaschewski--Pultr duality})} The categories $\TiSFrm[D]$ 
and $\TiTop[D]$ are dually equivalent.
\item \emph{({\bfseries Maruyama duality})} The categories $\TiSFrm[1]$ 
and $\TiTop[1]$ are dually equivalent.
\end{enumerate}
\end{corollary}

\begin{remark}
\leavevmode
\begin{enumerate}[cref=remark]
\item \label{rem:TiSFrm1-full-subcat}
Although $\FrmTi[1]$ is not a subcategory of $\FrmTi[D]$ (see \cref{rem:Frm1-not-subcategory}), this changes upon passing to spatial frames. Indeed, in the frame of opens of a $T_1$-space, $T_D$-primes coincide with $T_1$-primes. Therefore, a frame homomorphism between $T_1$-spatial frames is a $T_D$-morphism iff it is a $T_1$-morphism. Hence, $\TiSFrm[1]$ is a full subcategory of $\TiSFrm[D]$. Thus,  Maruyama duality is obtained by restricting Banaschewski--Pultr duality.

\item \label{rem:TiSFrm-not-subcat}
However, $\TiSFrm[1]$ (and hence $\TiSFrm[D]$ by \tref{rem:TiSFrm1-full-subcat}) is not a full subcategory of $\SFrm$. That is, there exist frame homomorphisms between $T_1$-spatial frames that are not $T_1$-morphisms. To see this, let $L_1$ be the frame of opens of an infinite space with the cofinite topology, and let $L_2$ be the frame of opens of a singleton space. Since both spaces are $T_1$, both $L_1$ and $L_2$ are $T_1$-spatial frames. Consider the frame homomorphism $h \colon L_1 \to L_2$ given by 
\[
h(a)= 
\begin{cases}
0, & a=0,\\
1, & a\neq 0.
\end{cases}
\]
Since $h_*(0)=0$, which is a coatom in $L_2$, but not a coatom in $L_1$, we see that $h$ is not a $T_1$-morphism.

\end{enumerate}
\end{remark}

Since $\varepsilon_i$ are homeomorphisms, $\Omega\colon \TiTop[i]\to\FrmTi[i]$ is fully faithful, with essential image $\TiSFrm[i]$.
Hence, the unit $\varphi_i\colon L\to\Omega\spec_iL$ gives a reflection onto $\TiSFrm[i]$.

\begin{corollary}[\bfseries $T_i$-spatial reflection]\label{c: td and t1 spatial reflection for frames}
For $i\in\{D,1\}$, $\TiSFrm[i]$ is reflective in $\FrmTi[i]$, with the reflector given by $L\mapsto\Omega\spec_iL$.
\end{corollary}

\subsection{\texorpdfstring{$T_2$}{T2}-spatial reflection}\label{T2 subsection}

The above $T_D$ and $T_1$-adjunctions 
arise from the same construction, using suitable classes of primes.
We show that the same construction can be carried out for the Hausdorff separation, yielding a $T_2$-adjunction and a $T_2$-spatial reflection.
However, in contrast to the $i = \{D,1\}$ cases, $T_2$-spaces are sober, so the resulting $T_2$-duality 
is a restriction of the classic duality between sober spaces and spatial frames (see \cref{sec:spatialization}).

Recalling that $b^* := \bigvee \{ x \in L \mid b \wedge x = 0 \}$ denotes the pseudocomplement, and writing $b\sqsubset a$ for $b\leq a$ and $b^*\not\leq a$, the next definition is well known (see, e.g., \cite[Sec.~III-3]{PP21}). 

\begin{definition}
A frame $L$ is \emph{Hausdorff} if for every $a\ne1$, $$a=\bigvee\{b\in L\mid b\sqsubset a\}.$$
\end{definition}

If $L$ is a Hausdorff frame, then
$\spec L$ is a Hausdorff space. More generally, the following lemma gives a condition on a prime of an arbitrary frame to be $T_1$ and  
be separated from every other prime.

\begin{lemma}\label{lem:hausdorff-frames}
Let $L$ be a frame and $p \in \spec L$. Suppose that $a=\bigvee\{b \in L \mid b \sqsubset a\}$ for every $a$ with $p\le a \neq 1$. Then $p$ is a $T_1$-prime and can be separated from every other prime by disjoint open sets. In particular, $\spec L$ is Hausdorff whenever $L$ is a Hausdorff frame. 
\end{lemma}

\begin{proof}
We first show that $p$ is a $T_1$-prime. Suppose that $p < a <1$. By hypothesis, $a=\bigvee \{b \in L \mid b \sqsubset a \}$. Since $a \nleq p$, there is $b \sqsubset a$ with $b \nleq p$. As $b \wedge b^* =0 \leq p$ and $p$ is prime, we obtain $b^* \leq p \leq a$, contradicting $b\sqsubset a$. Thus, $p$ is a coatom, and hence a $T_1$-prime. 

Let $q\in\spec L$ with $q\ne p$. Since $p$ is a
coatom and $q<1$, we have $p\not\le q$. Applying
the hypothesis to $a=p$, choose $b\sqsubset p$
with $b\not\le q$. Then $b^*\not\le p$, so
$p\in\varphi(b^*)$ and $q\in\varphi(b)$.
These open sets are disjoint since $b^*\wedge b=0$.

If $L$ is Hausdorff, then every prime satisfies the
hypothesis. Hence, $\spec L$ is Hausdorff.
\end{proof}

This motivates the following definition:

\begin{definition} \label{def:t2-prime}
Let $L$ be a frame. A prime $p \in L$ is a \emph{$T_2$-prime} if $p \leq a \neq 1$ implies $a= \bigvee \{  b \mid b \sqsubset a\}$ for every $a \in L$.
We write $\spec_2L$ for the subspace of $\spec L$ consisting of the $T_2$-primes.
\end{definition}

\begin{lemma}
\leavevmode
\begin{enumerate}[cref=lemma]
\item For every frame $L$, 
the space $\spec_2L$ is $T_2$.\label{lem: T2 spectrum}
\item If $L$ is a Hausdorff frame, then $\spec_2 L = \spec L$.\label{lem:spec2=spec}
\item If $X$ is a $T_2$-space, then $\spec_2 \Omega X = \spec \Omega X$.\label{lem:t2-epsilon}
\end{enumerate}
\end{lemma}

\begin{proof}
\tref{lem: T2 spectrum} Let $p,q \in \spec_2L$ with $p \ne q$. Without loss of generality, we may assume that $p \not\le q$. Since $\spec_2 L$ is a subspace of $\spec L$, the result follows from \cref{lem:hausdorff-frames}.

\tref{lem:spec2=spec} This is immediate from the definition of $\spec_2 L$.

\tref{lem:t2-epsilon} This follows from \tref{lem:spec2=spec} because $\Omega X$ is Hausdorff for every $T_2$-space $X$ (see, e.g., \cite[III-3.4.1]{PP21}).
\end{proof}

\begin{remark}
By contrast to \cref{lem:t2-epsilon}, for $i \in \{D,1\}$ it is not the case that $\spec_i \Omega X = \spec \Omega X$ for a $T_i$-space $X$. To see this, recall from \cref{rem:TiSFrm-not-subcat} that $\TiSFrm[i]$ is not a full subcategory of $\SFrm$. Thus, there exists a frame homomorphism ${h : \Omega X \to \Omega Y}$ between $T_i$-spatial frames that is not a $T_i$-morphism. Therefore, there exists $p \in \spec_i \Omega Y$ such that $h_*(p) \notin \spec_i \Omega X$ but $h_*(p) \in \spec \Omega X$, and so $\spec \Omega X \neq \spec_i \Omega X$.
\end{remark}

The following proposition provides a convenient way to think about $T_2$-primes.

\begin{proposition} \label{char:T2-prime}
A prime $p$ of a frame $L$ is a $T_2$-prime iff $p$ is a $T_1$-prime and $p=\bigvee\{b\in L\mid b\sqsubset p\}$.
\end{proposition}

\begin{proof}
The left-to-right implication follows from \cref{lem:hausdorff-frames}. 
Conversely, if $p$ is a $T_1$-prime, then $p$ is the only element $a$ with $p\le a \neq 1$, so $p$ is a $T_2$-prime since ${p=\bigvee\{b\in L\mid b\sqsubset p\}}$. 
\end{proof}

The following example shows that there are primes $p = \bigvee \{b \in L \mid b \sqsubset p\}$ which are not $T_2$-primes.

\begin{example}
Let $\Omega(X)$ be the frame of opens of a (nonempty) Hausdorff space $X$. Let $L$ be the frame obtained by adding a new top to $\Omega(X)$. Take any prime $p$ of $\Omega(X)$. Then $p$ is a prime of $L$ and $p = \bigvee \{b \in L \mid b \sqsubset p\}$ because $\Omega(X)$ is a Hausdorff frame (see \cite[Sec.~III-3.4.1]{PP21}). However, $p \leq 1_{\Omega(X)} \neq 1_L$ and  $1_\Omega(X) \neq \bigvee \{b \in L \mid b \sqsubset 1_{\Omega(X)}\}$, so $p$ is not a $T_2$-prime of $L$.  
\end{example}

\begin{definition}
\leavevmode
\begin{enumerate}[cref=definition]
\item A frame homomorphism $h\colon L\to L'$ is a \emph{$T_2$-morphism} if its right adjoint $h_*$ maps $T_2$-primes of $L'$ to $T_2$-primes of $L$.
\item Let $\FrmTi[2]$ be the wide subcategory of $\Frm$ consisting of the $T_2$-morphisms.\label{def:FrmTi-2}
\item A frame is \emph{$T_2$-spatial} if it is isomorphic to the frame of opens of a $T_2$-space.
\item Let $\TiSFrm[2]$ be the full subcategory of $\FrmTi[2]$ consisting of the $T_2$-spatial frames.\label{def:TiSFrm-2}
\end{enumerate}
\end{definition}

\begin{proposition}\label{prop:t2sfrm-full}
$\TiSFrm[2]$ is a full subcategory of $\SFrm$.
\end{proposition}

\begin{proof}
Let $L, L'$ be $T_2$-spatial frames, say $L = \Omega X$ and $L'=\Omega X'$ for some $T_2$-spaces $X$ and $X'$. By \cref{lem:t2-epsilon}, $\spec \Omega X = \spec_2 \Omega X$ and $\spec \Omega X' = \spec_2 \Omega X'$, so every frame homomorphism between $L$ and $L'$ is a $T_2$-morphism.
\end{proof}

\begin{definition} \label{def:TiTop-2}
Let $\TiTop[2]$ denote the category of $T_2$-spaces and continuous maps.
\end{definition}

By \cref{prop:t2sfrm-full}, for every continuous map $f\colon X\to Y$ between $T_2$-spaces, $\Omega f$ is a $T_2$-morphism. Thus, $\Omega$ is a functor $ \TiTop[2] \to \FrmTi[2]$. Moreover, for every $T_2$-space $X$, the map $\varepsilon \colon X \to \spec_2 \Omega X = \spec \Omega X$ is a homeomorphism. For consistency, we denote this map by $\varepsilon_2$. 
The definition of a $T_2$-morphism ensures that $\spec$ restricts to a functor on $\FrmTi[2]$, with $\spec_2(h)(p)=h_*(p)$. 

For $a\in L$, put 
\[
\varphi_2(a) :=\varphi(a)\cap\spec_2L = \{p \in \spec_2 L \mid a \nleq p\}.
\]
As before, it is straightforward to see that $\varphi_2\colon L\to\Omega\spec_2L$ is an onto frame homomorphism.

\begin{theorem}[\bfseries $T_2$-adjunction] \label{thm:t2-adj}
The functors $\spec_2$ and $\Omega$ yield a dual adjunction between $\FrmTi[2]$ and $\TiTop[2]$.
Its units are $\varphi_2\colon L\to\Omega\spec_2L$ and $\varepsilon_2\colon X\to\spec_2\Omega X$.
\end{theorem}

\begin{proof}
We first note that $\varphi_2$ is a $T_2$-morphism. 
Let $p \in \spec_2 \Omega \spec_2 L$. Then $p$ is a coatom of $\Omega \spec_2 L$, so there exists $p' \in \spec_2 L$ such that $p = (\spec_2 L) \setminus \cl\{p'\}$. Thus,
\[
(\varphi_2)_*(p) = \bigvee \{a \in L \mid \varphi_2(a) \subseteq p\} = \bigvee \{a \in L \mid p' \notin \varphi_2(a) \} = \bigvee \{a \in L \mid a \leq p'\} = p'.
\]
Thus, the proposed units are morphisms in the respective categories.
Their naturality is straightforward.
It remains to show that, for $X \in \TiTop[2]$ and $L \in \FrmTi[2]$, the following diagrams commute:
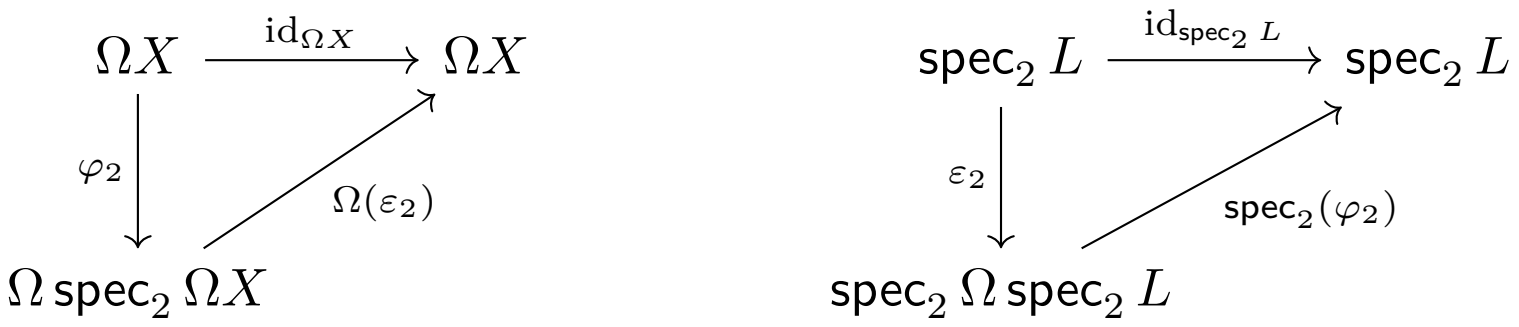
\[
\begin{tikzcd}[row sep=large]
\Omega X \ar[d, "\varphi_2"'] \ar[r, "\id_{\Omega X}"] & \Omega X  && \spec_2 L \ar[d, "\varepsilon_2"'] \ar[r, "\id_{\spec_2 L}"] & \spec_2 L \\
\Omega \spec_2 \Omega X \ar[ru, "\Omega(\varepsilon_2)"']  &&& \spec_2 \Omega \spec_2 L    \ar[ru, "\spec_2 (\varphi_2)"']
\end{tikzcd}
\]
The calculation above shows
that the right diagram commutes. 
For the left diagram, let $U\in\Omega X$.
For $x\in X$,
\[
x\in\varepsilon_2^{-1}(\varphi_2(U)) \iff \varepsilon_2(x) \in \varphi_2(U)
\iff U\nsubseteq X\setminus\cl\{x\}
\iff x\in U.
\]
Hence, $\Omega(\varepsilon_2)\circ\varphi_2=\id_{\Omega X}$.
\end{proof}

\begin{proposition}\label{prop:t2-phi-unit}
Let $L$ be a frame. The following are equivalent: 
\begin{enumerate}[cref=proposition]

\item $L$ is $T_2$-spatial; \label{prop:t2-phi-unit-2}
\item $L$ is spatial and Hausdorff; \label{prop:t2-phi-unit-1}
\item $\varphi_2\colon L\to\Omega\spec_2L$ is an isomorphism.\label{prop:t2-phi-unit-3}
\end{enumerate}
\end{proposition}

\begin{proof}
\tref{prop:t2-phi-unit-2}$\Leftrightarrow$\tref{prop:t2-phi-unit-1}
The frame $L$ is $T_2$-spatial iff $L=\Omega(X)$ for some Hausdorff space $X$. On the other hand, $L$ is      spatial and Hausdorff iff $L$ is Hausdorff and $L=\Omega(X)$ for some space $X$, which can be assumed to be $T_0$. These two conditions are equivalent since a $T_0$-space $X$ is Hausdorff iff $\Omega(X)$ is Hausdorff (see  
\cite[Sec.~III-3.4.1]{PP21}). 

\tref{prop:t2-phi-unit-2}$\Rightarrow$\tref{prop:t2-phi-unit-3} Suppose that $L$ is $T_2$-spatial.
Replacing $L$ by an isomorphic frame, we may assume that $L=\Omega X$ for a $T_2$-space $X$.
By \cref{lem:t2-epsilon}, $\spec L = \spec_2 L$. Thus, $\varphi = \varphi_2$, and $\varphi$ is an isomorphism since $L$ is spatial.

\tref{prop:t2-phi-unit-3}$\Rightarrow$\tref{prop:t2-phi-unit-2} If $\varphi_2$ is an isomorphism, then $L\cong\Omega\spec_2L$, and \cref{lem: T2 spectrum} yields that $L$ is $T_2$-spatial.
\end{proof}

\begin{remark}
\cref{prop:t2-phi-unit-1} describes $T_2$-spatial frames as those $T_2$-frames that are spatial. This description is not available for $T_1$ and $T_D$-spatial frames because the notions of $T_D$ and $T_1$-frames are lacking for non-spatial frames.
\end{remark}

Since both units of the $T_2$-adjunction are isomorphisms precisely on $\TiTop[2]$ and $\TiSFrm[2]$ (see the paragraph after \cref{def:TiTop-2} and \cref{prop:t2-phi-unit}), the adjunction restricts to the following duality.

\begin{corollary}[\bfseries $T_2$-duality]\label{t2-duality}
The categories $\TiSFrm[2]$ and $\TiTop[2]$ are dually equivalent.
\end{corollary}

\begin{remark}\label{rem:T2-duality}
Unlike the $T_D$ and $T_1$-dualities, 
the $T_2$-duality can be obtained directly by restricting the classic duality between sober spaces and spatial frames since every $T_2$-space is sober and $\TiSFrm[2]$ is a full subcategory of $\SFrm$ (\cref{prop:t2sfrm-full}). 
However, the $T_2$-adjunction is not a restriction of the classic adjunction between topological spaces and frames. It cannot even be extended to the category of sober spaces with $T_2$-maps: let $S=\{0,1\}$ be the Sierpinski space with open sets $\varnothing$, $\{1\}$, and $S$. 
Then $S$ is sober, but $\spec_2 \Omega S = \varnothing$. Thus, the same argument as in \cref{rem:maruyama} applies.
\end{remark}

By \cref{prop:t2-phi-unit}, the $T_2$-adjunction
also gives rise to the following reflection:

\begin{corollary}[\bfseries $T_2$-spatial reflection]\label{c: t2 spatial reflection for frames}
$\TiSFrm[2]$ is reflective in $\FrmTi[2]$, with the reflector $L\mapsto\Omega\spec_2L$.
\end{corollary}

\begin{proof}
By \cite[p.~91]{MacLane1971}, it is enough to observe that for each $L \in \FrmTi[2]$ and $M \in \TiSFrm[2]$, every $T_2$-morphism $f : L \to M$ factors through $\Omega\spec_2 : \Omega\spec_2 L \to M$ because $M = \Omega\spec_2 M$.
\end{proof}

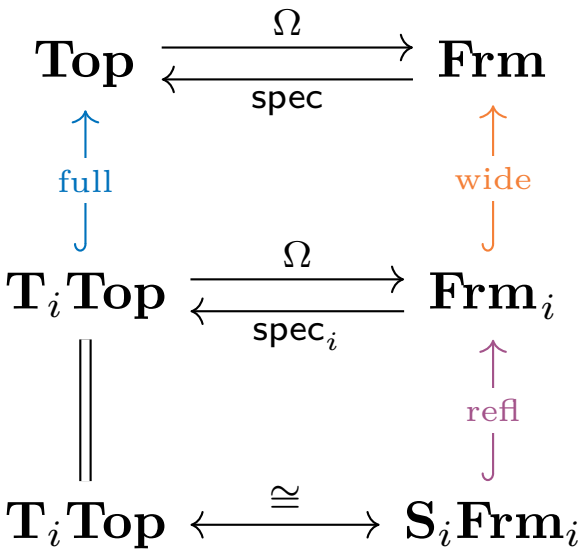
\begin{figure}[H]
\centering
\begin{tikzcd}[sep=large]
\Top \ardual{r}{\Omega}{\spec}{\varepsilon}{\varphi} & \Frm \\ 
\TiTop \ar[u,full] \ardual{r}{\Omega}{\spec_i}{\varepsilon_i}{\varphi_i} & \Frm_i \ar[u,wide] \\ 
\TiTop \ar[r, <->, "\cong"] \ar[u, equals] & \TiSFrm \ar[u,refl]
\end{tikzcd}
\caption{The $T_i$-adjunction, the $T_i$-duality, and the $T_i$-spatial reflection of frames ($i=D,1,2$).}
\label{fig:Ti-adjunction}
\end{figure}

We thus arrive at the diagram in \cref{fig:Ti-adjunction}, where in addition to the notation of \cref{fig:spatialization}, 

\begin{itemize}
\item
\begin{tikzcd}[cramped,column sep=large]
\cat{A} \ar[r, wide] & \cat{B}
\end{tikzcd}
denotes that $\cat{A}$ is a wide subcategory of $\cat{B}$;
\item
\begin{tikzcd}[cramped,column sep=large]
\cat{A} \ar[r, equals] & \cat{B}
\end{tikzcd}
denotes that $\cat{A} = \cat{B}$.
\end{itemize}

For the reader's convenience, 
the categories of topological spaces and frames considered in this paper are listed in \cref{tab:top-cats,tab:frm-cats} at the end of the paper.

\section{\texorpdfstring{$T_i$}{Ti}-coreflections of spaces}\label{sec: Ti-coreflections}

In this section we utilize the spatial $T_i$-reflections of the previous section, for $i\in\{D,1,2\}$, to obtain the corresponding coreflections of sober spaces. The resulting subcategories of sober spaces are described using the notion of Jacobson space, which plays an important role in algebraic geometry (see, e.g., \cite[Def.~0-2.8.1]{GD71}), which we further generalize to 
that of locally Jacobson space.
We then generalize these results 
to describe the $T_i$-coreflections 
of all topological spaces with certain maps, including the case $i=0$, yielding a generalization of the $T_D$-coreflection of $T_0$-spaces of Banaschewski and Pultr \cite{BP10}.

\subsection{\texorpdfstring{$T_i$}{Ti}-points}

We begin by observing that \cref{c: td and t1 spatial reflection for frames,c: t2 spatial reflection for frames} automatically restrict to spatial frames.

\begin{definition}
For $i \in \{D,1,2\}$, let $\SFrmTi$ be the wide subcategory of $\SFrm$ consisting of $T_i$-morphisms. 
\label{def:SFrmTi}
\end{definition}

\begin{theorem} \label{thm:spatial-reflection-restriction}
For $i \in \{D,1,2\}$, $\TiSFrm$ is reflective in $\SFrmTi$, with the reflector given by $L \mapsto \Omega\spec_i L$.
\end{theorem}

By the duality between $\Sob$ and $\SFrm$, we can obtain a coreflection on the spatial side. To do so, we need to identify the subcategories of $\Sob$ that arise as the essential images of $\SFrmTi$ and $\TiSFrm$ under $\spec \colon \SFrm \to \Sob$. 
The coreflections are obtained by sending a sober space $X$ to its frame of opens $\Omega X$, applying the $T_i$-spatial reflection to obtain $\Omega \spec_i \Omega X$, and then passing back to sober spaces via $\spec$. The resulting space is

\[
\underbrace{\spec \Omega}_{=\s} \spec_i \Omega X,
\]
which is precisely the soberification of $\spec_i \Omega X$.
If $X$ is a $T_0$-space, then $\varepsilon \colon X \to \spec \Omega X$ is a topological embedding.
As we will see, the image $\varepsilon X$ contains $\spec_i \Omega X$, 
so we can identify a subspace of $X$ that corresponds to $\spec_i \Omega X$. 

\begin{definition} \label{def:ti-points}
Let $X$ be a topological space. We call $x \in X$
\begin{enumerate}
\item a {\em $T_D$-point} if $\{x\}$ is locally closed;
\item a {\em $T_1$-point} if $\{x\}$ is closed;
\item a {\em $T_2 $-point} if $\{x\}=\bigcap\{\cl U\mid x\in U\in\Omega X\}$.
\end{enumerate}
For $i \in \{D,1,2\}$, we write $T_i X$ for the set of $T_i$-points of $X$. 
\end{definition}

The following lemma justifies the above definition.

\begin{lemma} \label{lem:Ti-points-Ti-space}
Let $i \in \{D,1,2\}$. A topological space $X$ is a $T_i$-space iff $X = T_iX$. In particular, $T_i X$ is a $T_i$-space.
\end{lemma}

\begin{proof}
This is immediate for $i=D,1$ since $T_D$-points are locally closed points and $T_1$-points are closed points. The case for $i = 2$ follows from \cite[Lem.~6.3(1), 7.7(1)]{BR23}.
\end{proof}

\begin{proposition}\label{spec_iomega}
Let $i \in \{D,1,2\}$.
If $X$ is a $T_0$-space, then $\spec_i\Omega X = \varepsilon[T_iX]$.
\end{proposition}

\begin{proof}
The case $i = D$ follows from \cite[Props.~2.3.2 and 2.7.1]{BP10}.

Let $i= 1$. If $x \in T_1X$, then $\{x\}$ is closed. Thus, $\varepsilon(x)=X\setminus\{x\}$ is a coatom of $\Omega X$, so $\varepsilon(x) \in \spec_1 \Omega X$. Now, suppose $U \in \spec_1 \Omega X$, so
$U$ is a coatom of $\Omega X$. Then $U \neq X$. 
Let $x\in X\setminus U$. We claim that $X\setminus U=\{x\}$. Otherwise, choose $y\in X\setminus U$ with $y\neq x$. Since $X$ is $T_0$, there is $V \in \Omega X$ containing exactly one of $x,y$. 
Without loss of generality, $x\in V$ and $y\notin V$. Therefore, $U\subsetneq U\cup V\subsetneq X$,
contradicting that $U$ is a coatom. 
Since $U$ is open, $\{x\}$ is closed, so $x\in T_1X$. Moreover, $
U=X\setminus\{x\}
=X\setminus\cl\{x\}
=\varepsilon(x)$, and hence $\spec_1\Omega X=\varepsilon[T_1X]$.

Let $i=2$. If $x \in T_2 X$, then $\{x\}$ is closed, so $x$ is a $T_1$-point, and hence  $\varepsilon(x) = X \setminus \{x\}$ is a $T_1$-prime by the above. To see that $\varepsilon(x)$ is a $T_2$-prime, it is enough by \cref{char:T2-prime} to show that $\varepsilon(x) = \bigcup \{U\in\Omega X\mid U\sqsubset \varepsilon(x)\}$. Since $\varepsilon(x) = X \setminus \{x\}$, to prove the nontrivial inclusion, let 
$y \ne x$. 
Because $x$ is a $T_2$-point, there are disjoint open neighborhoods $U_y$ and $U_x$ of $y$ and $x$, respectively.
Then $U_y\subseteq X\setminus\{x\}$ and $x\in {U_y}^*$, so $U_y\sqsubset X\setminus\{x\}$.
Thus, $\varepsilon(x)$
is a $T_2$-prime. 
Conversely, let $U \in \spec_2 \Omega X$. Then $U \in \spec_1 \Omega X$, so $U = \varepsilon(x) = X \setminus \{x\}$ for some $T_1$-point $x$. 
Let $y\ne x$.
Since $y\in U=\bigcup\{V\in\Omega X\mid V\sqsubset U\}$, there is $V\sqsubset U$ with $y\in V$.
Because $V^*\nsubseteq U$, we have $x\in V^*$.
Therefore, $V$ and $V^*$ are disjoint open neighborhoods of $y$ and $x$, respectively.
Thus, $x$ is a $T_2$-point, so $U \in \varepsilon[T_2 X]$, and hence $\spec_2 \Omega X = \varepsilon [T_2 X]$.
\end{proof}

As a consequence, we obtain:

\begin{corollary}
Let $L$ be a frame and $i \in \{D,1,2\}$.
\begin{enumerate}[cref=corollary]
\item $\spec_i L \subseteq T_i \spec L$. \label{speci-subset-tispec}
\item If $L$ is spatial, then $\spec_i L = T_i \spec L$.\label{speci=tispec}
\end{enumerate}
\end{corollary}

\begin{proof}
\tref{speci-subset-tispec}
That $\spec_D L \subseteq T_D \spec L$ follows from the same argument as in the proof of \cite[Prop.~3.3.2]{BP10}. 
That $\spec_1 L \subseteq T_1 \spec L$ follows from 
the proof of \cite[Prop.~2.5(1)]{Mar20}. That $\spec_2 L \subseteq T_2 \spec L$ follows from \cref{lem:hausdorff-frames} by observing that $p \in \spec L$ is a $T_2$-point iff $p$ can be separated from every other prime by disjoint open sets.

\tref{speci=tispec} Since $L$ is spatial, $L = \Omega X$ for some sober space $X$. Therefore, 
\[
\spec_i L = \spec_i \Omega X = \varepsilon[T_i X] = T_i \varepsilon [X] = T_i \spec L,
\] 
where the second equality follows from \cref{spec_iomega} and the third equality holds since $\varepsilon$ is a homeomorphism.
\end{proof}
\begin{remark}
An alternative proof of \cref{speci-subset-tispec} can be obtained by observing that $\varphi : L \to \Omega \spec L$ preserves $T_i$-primes. Thus, by \cref{spec_iomega}, if $p \in \spec_i L$, then $\varphi(p) \in \spec_i \Omega \spec L = \varepsilon[T_i \spec  L]$. Therefore, $p \in T_i \spec L$ because $\varphi(q) = \varepsilon(q)$ for each $q \in \spec L$ and $\varepsilon : \spec L \to \spec \Omega \spec L$ is injective.
\end{remark}

The inclusion in \cref{speci-subset-tispec} can be strict as the following example shows.

\begin{example} \label{rem: speci}  
Let $B$ be a (nontrivial) complete atomless Boolean algebra. We stack countably many copies of $B$ underneath each other so that the top of the next is identified with the bottom of the previous copy. We then add a new bottom element to the resulting poset (see \cref{fig:frame-speci}). Thus, we let $L = ((B \setminus \{0_B\}) \times \mathbb N) \cup \{\bot\}$, where the order is defined by letting $\bot$ be the bottom element and 
setting for $(a,n),(b,m) \in L \setminus \{\bot\}$, 
\[
(a,n) \leq (b,m) \iff \begin{cases}
n > m \text{ or} \\
n = m \text{ and } a \leq b.
\end{cases}
\] 
It is easy to verify that $L$ is a frame. 
Since $\spec B = \varnothing$, we see that $\spec L = \{\bot\}$. Therefore, $\bot \in T_i \spec L$. However, $\bot$ is not covered, so $\bot \notin \spec_i L$. In fact, $\spec_i L = \varnothing$. 
\end{example}
\begin{figure}[H]
\begin{center}
\begin{tikzpicture}[
bullet/.style={fill,circle,inner sep=2pt},scale=.5]
\draw[thick] (0,0) ellipse (1 and 1.25) node at (0,0) {};
\draw[thick] (0,-2.5) ellipse (1 and 1.25) node at (0,0) {};
\draw[thick] (0,-5) ellipse (1 and 1.25) node at (0,0) {};
\begin{scope}[nodes=bullet]
\node[label={[right, xshift=10pt]:{$(1_B,0)$}}] (0) at (0,1.25) {};
\node[label={[right, xshift=10pt]:{$(1_B,1)$}}] (1) at (0,-1.25) {};
\node[label={[right, xshift=10pt]:{$(1_B,2)$}}] (2) at (0,-3.75) {};
\node[label={[right, xshift=10pt]:{$(1_B,3)$}}] (3) at (0,-6.25) {};
\node[label=right:$\bot$] (bot) at (0,-8) {};
\end{scope}
\path (0,-6.25) -- node[auto=false]{\vdots} (0,-7.5);
\end{tikzpicture}
\end{center}
\caption{A frame $L$ such that $T_i \spec L \nsubseteq \spec_i L$ for all $i \in \{D,1,2\}$}\label{fig:frame-speci}
\end{figure}

\subsection{Jacobson and locally Jacobson spaces}

We next describe, for $i=D,1,2$ and a topological space $X$, the soberification of $T_i X$ and the spaces that arise this way. Recall (see, e.g., \cite[I-4.1.2]{PP12}) that the {\em Skula topology} on $X$ is the topology with a basis consisting of locally closed subsets of $X$. 
We call closure in the Skula topology the \emph{Skula closure}. If $X$ is sober, the soberification $\s T_i X$ of $T_i X$ can be realized as its Skula closure in $X$ (see \cite[Cor.~3.6]{KL09}). Moreover, the Skula topology on $\s T_i X$ is the subspace topology induced by the Skula topology on $X$. Therefore, $T_i X$ is dense in the Skula topology of its soberification. 
To characterize the sober spaces $X$ where $T_i X$ is dense in the Skula topology, we 
recall:  

\begin{definition}[{\cite[Def.~0-2.6.3]{GD71}}] A subset $Y$ of a topological space $X$ is \emph{very dense} provided $F = \cl(F \cap Y)$ for each closed $F \subseteq X$.
\end{definition}

\begin{lemma}[see, e.g., {\cite[4.5.20]{DST19}}]
\label{Skula-dense-very-dense}
Let $X$ be a topological space. For a subspace $Y \subseteq X$, the following are equivalent.
\begin{enumerate}
\item $Y$ is very dense.
\item $Y$ is dense in the Skula topology.
\item The frame homomorphism $\Omega X \to \Omega Y$ given by $U \mapsto U \cap Y$ is an isomorphism.
\end{enumerate}
\end{lemma}

\begin{theorem}\label{char-Jacobson-sober}
Let $i \in \{D,1,2\}$. For a topological space $X$, the following are equivalent.
\begin{enumerate}[cref=theorem]
\item $T_i X$ is very dense. \label{jacobson-1}
\item $T_i X$ is dense in the Skula topology.
\label{jacobson-2}
\item The restriction map $U \mapsto U \cap T_i X$ is an isomorphism $h \colon \Omega X \to \Omega T_i X$.
\label{jacobson-3}
\item The map $\spec h \colon \s  T_i X \to \s X$ is a homeomorphism. 
\label{jacobson-4}
\end{enumerate}
If $X$ is $T_0$, the previous conditions are equivalent to the following.
\begin{enumerate}[resume, cref=theorem]
\item $X$ has a very dense $T_i$-subspace.
\label{jacobson-5}
\item $X$ has a $T_i$-subspace which is dense in the Skula topology.
\label{jacobson-5.5}
\item $\Omega X$ is $T_i$-spatial.
\label{jacobson-6}
\item $\s X \cong \s Y$ for some $T_i$-space $Y$.
\label{jacobson-7}
\end{enumerate}
If $X$ is sober, the previous conditions are equivalent to the following.
\begin{enumerate}[resume, cref=theorem]
\item 
The map $\varepsilon^{-1} \circ \spec h \colon \s T_i X \to X$ is a homeomorphism. .\label{jacobson-7.5}
\item $X$ is homeomorphic to the soberification of a $T_i$-space.\label{jacobson-8}
\end{enumerate}
\end{theorem}

\begin{proof}
The equivalences of 
\tref{jacobson-1} to \tref{jacobson-3} follow from \cref{Skula-dense-very-dense}. Recalling that $\s = \spec \Omega$, the equivalence \tref{jacobson-3}$\Leftrightarrow$\tref{jacobson-4} follows from \cref{thm:DP}. 
The equivalence of 
\tref{jacobson-5}$\Leftrightarrow$\tref{jacobson-5.5} and the fact that both imply \tref{jacobson-6} also follow from \cref{Skula-dense-very-dense}. The equivalence \tref{jacobson-6}$\Leftrightarrow$\tref{jacobson-7} follows from \cref{thm:DP}. If $X$ is sober, then the equivalences \tref{jacobson-4}$\Leftrightarrow$\tref{jacobson-7.5} and \tref{jacobson-7}$\Leftrightarrow$\tref{jacobson-8} are immediate. Thus, it suffices to show that if $X$ is $T_0$, then \tref{jacobson-1}$\Rightarrow$\tref{jacobson-5} and \tref{jacobson-6}$\Rightarrow$\tref{jacobson-3}.

\tref{jacobson-1}$\Rightarrow$\tref{jacobson-5} $T_iX$ is a $T_i$-space by \cref{lem:Ti-points-Ti-space}.

\tref{jacobson-6}$\Rightarrow$\tref{jacobson-3} Since $\Omega X$ is $T_i$-spatial, $\varphi_i \colon \Omega X \to \Omega \spec_i \Omega X$ is an isomorphism by \cref{BP-duality}
(for $i=D,1$) and \cref{prop:t2-phi-unit}
(for $i=2$). By \cref{spec_iomega}, $\varepsilon|_{T_i X} \colon T_i X \to \spec_i \Omega X$ is a homeomorphism, so $\Omega(\varepsilon|_{T_i X}) \colon \Omega \spec_i \Omega X \to \Omega T_i X$ is an isomorphism. For each $U \in \Omega X$, we have 
\begin{align*}
(\Omega(\varepsilon|_{T_i X}) \circ \varphi_i) (U)
&= \{ x \in T_iX \mid \varepsilon(x) \in \varphi_i(U) \} \\
&= \{x \in T_i X \mid U \nsubseteq X \setminus \cl\{x\}\}\\
&= \{ x \in T_iX \mid x \in U \} \\
&= U \cap T_i X =h(U). 
\end{align*}
Thus, $h = \Omega(\varepsilon|_{T_i X}) \circ \varphi_i$, and hence $h$ is an isomorphism. 
\end{proof}

\begin{remark}
For $T_0$-spaces, 
the equivalences of \tref{jacobson-1}, \tref{jacobson-2}, \tref{jacobson-5}, \tref{jacobson-5.5}, and \tref{jacobson-7} 
of the above theorem for $i \in \{D,1\}$ are established in 
\cite[Sec.~2]{Hof79}.
\end{remark}

In algebraic geometry, spaces such that $T_1$-points are very dense are known as \emph{Jacobson spaces} (see, e.g., \cite[Def.~0-2.8.1]{GD71}). This motivates the following:

\begin{definition}\label{def: J and locally J}
Call a topological space $X$ 
\emph{Jacobson} if $T_1 X$ is very dense, and 
\emph{locally Jacobson} if $T_D X$ is very dense. 
\end{definition}

The next proposition justifies why
we don't need a new notion 
for $T_2$-points being very dense. 

\begin{proposition}\label{t2-jacobson=Hausdorff}
A topological space $X$ is Hausdorff iff $T_2 X$ is very dense in $X$. Consequently, if $i = 2$, the conditions \tref{jacobson-1}--\tref{jacobson-8} of \cref{char-Jacobson-sober} are equivalent to $X$ being Hausdorff.
\end{proposition}

\begin{proof}
If $X$ is Hausdorff, $T_2X = X$, so $T_2X$ is very dense in $X$ trivially.
Conversely, suppose 
$T_2 X$ is very dense in $X$. By \cref{lem:Ti-points-Ti-space}, it suffices to show that $X = T_2 X$. Let $x \in X$. Since $T_2 X$ is very dense, there is $y \in T_2 X$ such that $y \in \cl \{x\}$. We show that $x = y$. Because $y \in T_2 X$, \[
\{y\} = \bigcap \{\cl U \mid y \in U \in \Omega X\}.
\]
But $y \in U$ implies $x \in U$ since $y \in \cl \{x\}$. Thus, $x \in \{y\}$, and hence $x = y \in T_2 X$.
\end{proof}

By \cref{char-Jacobson-sober,t2-jacobson=Hausdorff}, the spaces which arise as soberifications of $T_i$-points are locally Jacobson sober spaces (for $i=D$), Jacobson sober spaces (for $i=1$), and Hausdorff spaces (for $i=2$). This characterizes the objects which are in the essential image of $\spec \colon \TiSFrm \to \Sob$.
We next characterize the maps that are in the essential image.

\begin{definition}
Let $i \in \{D,1,2\}$.
A continuous map $f \colon X \to Y$ is a \emph{$T_i$-map} if $$x \in T_iX \implies f(x) \in T_iY.$$ 
\end{definition}

\begin{proposition}\label{T_i-mapsandT_i-morphisms}
Let $i \in \{D,1,2\}$.
A continuous map $f \colon  X \to Y$ between $T_0$-spaces is a $T_i$-map iff $\Omega f$ is a $T_i$-morphism.
\end{proposition}

\begin{proof}
Since $X$ and $Y$ are $T_0$, the maps $\varepsilon_X \colon X \to \spec \Omega X$ and $\varepsilon_Y \colon Y \to \spec \Omega Y$ are topological embeddings.
Moreover, by naturality of $\varepsilon$, the diagram
\[\begin{tikzcd}
X \ar[d, "\varepsilon_X"'] \ar[r, "f"] & Y \ar[d, "\varepsilon_Y"] \\
\ar[r, "f_*"'] \spec \Omega X & \spec \Omega Y
\end{tikzcd}\]
commutes, i.e. $\varepsilon_Y \circ f = f_* \circ \varepsilon_X$. Thus,
\begin{align*}
\Omega(f) \text{ is a } T_i \text{-morphism}
& \iff f_*[\spec_i \Omega X] \subseteq \spec_i \Omega Y\\
& \iff f_*[\varepsilon_X [T_iX]]\subseteq \varepsilon_Y[T_i Y] && \text{by \cref{spec_iomega}}\\
& \iff \varepsilon_Y f[T_iX]\subseteq \varepsilon_Y[T_iY] && \text{by the diagram above}\\
& \iff f[T_iX]\subseteq T_iY && \varepsilon_Y \text{ is an embedding.} \qedhere
\end{align*}
\end{proof}

\begin{definition}
For $i \in \{D,1,2\}$, 
\begin{enumerate}[cref=definition]
\item let $\TopTi$ and $\SobTi$ be the wide subcategories of 
$\Top$ and $\Sob$ consisting of $T_i$-maps;\label{def:TopTi-D,1,2}\label{def:SobTi-D,1,2}
\item let \LJSob be the full subcategory of $\SobTi[D]$ consisting of locally Jacobson 
spaces;\label{def:LJSob}
\item let \JSob be the full subcategory of $\SobTi[1]$ consisting of Jacobson 
spaces.\label{def:JSob}
\end{enumerate}
\end{definition}

\begin{theorem}\label{essential-image}
For  $i \in \{D,1,2\}$, the dual equivalence between $\SFrm$ and $\Sob$ restricts to a dual equivalence between $\SFrmTi$ and $\SobTi$, and further restricts to a dual equivalence between $\TiSFrm$ and $\LJSob$ \emph(for $i=D$\emph), $\JSob$ \emph(for $i=1$\emph), or $\TiTop[2]$ \emph(for $i=2$\emph).
\end{theorem}
\begin{proof}
Let $h$ 
be a frame homomorphism between spatial frames. By \cref{{thm:DP},T_i-mapsandT_i-morphisms}, $h$ is a $T_i$-morphism iff $\spec h$ is a $T_i$-map. Thus, the dual equivalence between $\SFrm$ and $\Sob$ restricts to a dual equivalence between $\SFrmTi$ and $\SobTi$. 
By \cref{char-Jacobson-sober,t2-jacobson=Hausdorff}, a spatial frame $L$ is $T_i$-spatial iff $\spec L$ is locally Jacobson for $i=D$, Jacobson for $i=1$, and Hausdorff for $i=2$. Hence, the equivalence further restricts to the claimed categories.   
\end{proof}

\begin{corollary}\label{coreflectiveinSobi}
For $i \in \{D,1,2\}$,  
$\LJSob$, $\JSob$,
and $\TiTop[2]$ are coreflective in $\SobTi$, 
with the coreflectors given by $X\mapsto\s T_iX$ $(\mbox{for } i=D,1)$
and $X\mapsto T_2X$ $(\mbox{for } i=2)$. 
\end{corollary}
\begin{proof}
By \cref{thm:spatial-reflection-restriction,essential-image}, these 
categories are coreflective in $\SobTi$, with the coreflector given by $X\mapsto \spec \Omega \spec_i \Omega X$. By \cref{spec_iomega}, $\spec_i \Omega X$ is naturally homeomorphic to $T_i X$. Thus, the coreflector is naturally isomorphic to $X \mapsto \s T_i X$. For $i=2$, observe that $\s T_2 X \cong T_2 X$ since $T_2 X$ is sober.
\end{proof}

We now show that the coreflective subcategoriss of the above corollary are equivalent to $\TiTop$. As a result, we derive Banaschewski-Pultr and Maruyama dualities of \cref{BP-duality} as corollaries.

\begin{lemma}\label{Ti-and-si}
Let $i \in \{D,1,2\}$.
\begin{enumerate}[cref=lemma]
\item The assignment $X \mapsto T_i X$ extends to a functor 
\[
T_i : \Sob_i \to \TiTop
\]
by sending  a $T_i$-map $f : X \to Y$ to its restriction    $T_i X \to T_i Y$. \label{Ti-functor}

\item The soberification functor $\s : \Top \to \Sob$ restricts to a functor 
\label{Si-functor}
\[
\s_i : \TiTop \to \Sob_i.
\]
\end{enumerate}
\end{lemma}
\begin{proof}
\tref{Ti-functor} This follows from \cref{lem:Ti-points-Ti-space} and the definition of $\Sob_i$.

\tref{Si-functor} Let $f : X \to Y$ be a continuous map between $T_i$-spaces. 
It suffices to show that $\s f$ is a $T_i$-map. By \cref{T_i-mapsandT_i-morphisms}, 
$\Omega f$ is a $T_i$-morphism. Therefore, it follows from \cref{thm:DP} that $\Omega \spec \Omega f = \Omega \s f$ is a $T_i$-morphism, and hence $\s f$ is a $T_i$-morphism by \cref{T_i-mapsandT_i-morphisms}. 
\end{proof}

\begin{theorem} \label{jacobson-adjunction}
Let $i \in \{D,1,2\}$.
\begin{enumerate}[cref=theorem]
\item \label{jacobson-adjunction-1}
The functors $\s_i$ and $T_i$ of 
\cref{Ti-and-si}
yield an adjunction between $\TiTop$ and $\Sob_i$. 
\item\label{jacobson-adjunction-2}
This adjunction restricts to an equivalence between $\TiTop$ and $\LJSob$ \textup(for $i = D$\textup), $\JSob$ \textup(for $i =1$\textup), and $\TiTop[2]$ \textup(for $i = 2$\textup). 
\end{enumerate}
\end{theorem}

\begin{proof}
\tref{jacobson-adjunction-1} 
Let $X$ be a $T_i$-space. By \cref{lem:Ti-points-Ti-space,spec_iomega,speci=tispec},  
\[
\varepsilon[X] = \varepsilon[T_i X] = \spec_i \Omega X = T_i \spec \Omega X = T_i \s X.
\]
Hence, $\varepsilon : X \to \s X$ corestricts to a homeomorphism 
\[
\e_i : X \to T_i \s X.
\]
Moreover, 
by naturality of $\varepsilon$, we have $\s\e_i \circ \varepsilon = \varepsilon \circ \e_i$.

Let $Y$ be a sober space. Then $\varepsilon : Y \to \s Y$ is a homeomorphism. Set $\alpha_i = \varepsilon^{-1} \circ \s e_i$, where $e_i : T_i Y \to Y$ is the inclusion. Observe that $\s e_i = \spec h$, where $h \colon \Omega X \to \Omega T_iX$ is the restriction $U \mapsto U \cap T_iX$ (see \cref{jacobson-3}). Then $\alpha_i : \s T_i Y \to Y$ is a unique continuous map 
such that $\varepsilon \circ \alpha_i = \s e_i$. By the naturality of $\varepsilon$,  
the following diagram commutes.
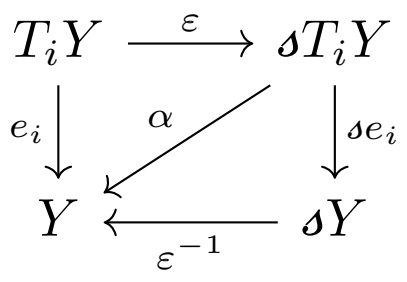
\[\begin{tikzcd}
T_i Y \ar[d, "e_i"'] \ar[r, "\varepsilon"] & \s T_i Y \ar[d, "\s e_i"] \ar[dl, "\alpha"']\\
Y  &  \ar[l, "\varepsilon^{-1}"]\s Y 
\end{tikzcd}\]
Thus, $\alpha_i \circ \varepsilon = e_i$.

We show that $\e_i : X \to T_i \s X$ is the unit and  $\alpha_i : \s T_i Y \to Y$ is the counit of the adjunction. It suffices to show that the following diagrams commute. 
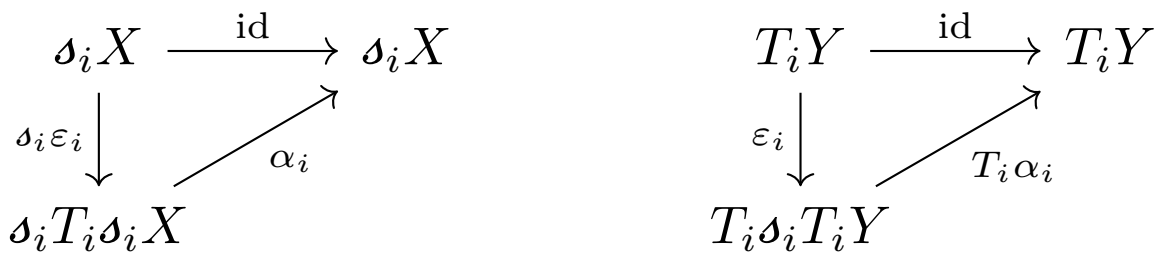
\[
\begin{tikzcd}
\s_i X \ar[d, "\s_i \e_i"'] \ar[r, "\id"] & \s_i X\\ 
\s_i T_i \s_i X \ar[ur, "\alpha_i"']
\end{tikzcd}
\qquad
\qquad
\begin{tikzcd}
T_i Y \ar[d, "\e_i"'] \ar[r, "\id"] & T_i Y\\ 
T_i \s_i T_i Y \ar[ur, "T_i \alpha_i"']
\end{tikzcd}
\]
The right diagram commutes because 
\[
(T_i \alpha_i \circ \e_i)(y) = (\alpha_i \circ \varepsilon)(y) = e_i(y) = y
\]
for each $y \in T_i Y$. For the left diagram, for each $x \in X$,
\[
(\alpha_i \circ \s_i \e_i \circ \varepsilon)(x) = (\alpha_i \circ \varepsilon \circ \e_i)(x) = (e_i \circ \e_i)(x) = \e_i(x) = \varepsilon(x).
\]
By uniqueness of $\varepsilon$, we have $\alpha_i \circ \s \e_i = \id$. 

\tref{jacobson-adjunction-2} As noted in \tref{jacobson-1}, $\e_i$ is a homeomorphism for each $T_i$-space $X$. Let $Y$ be a sober space. Since $\alpha_i = \varepsilon^{-1} \circ \s e_i = \varepsilon^{-1} \circ \spec h$, it follows from \cref{char-Jacobson-sober} that $T_i Y$ is very dense in $Y$ iff $\alpha_i $ is a homeomorphism. 
Thus, the adjunction of \tref{jacobson-1} restricts to the desired categories.
\end{proof}

\begin{remark}
\cref{BP-duality} is now an immediate consequence of \cref{essential-image,jacobson-adjunction}, providing an alternative perspective on both  Banaschewski-Pultr 
and Maruyama dualities. 
\end{remark}    

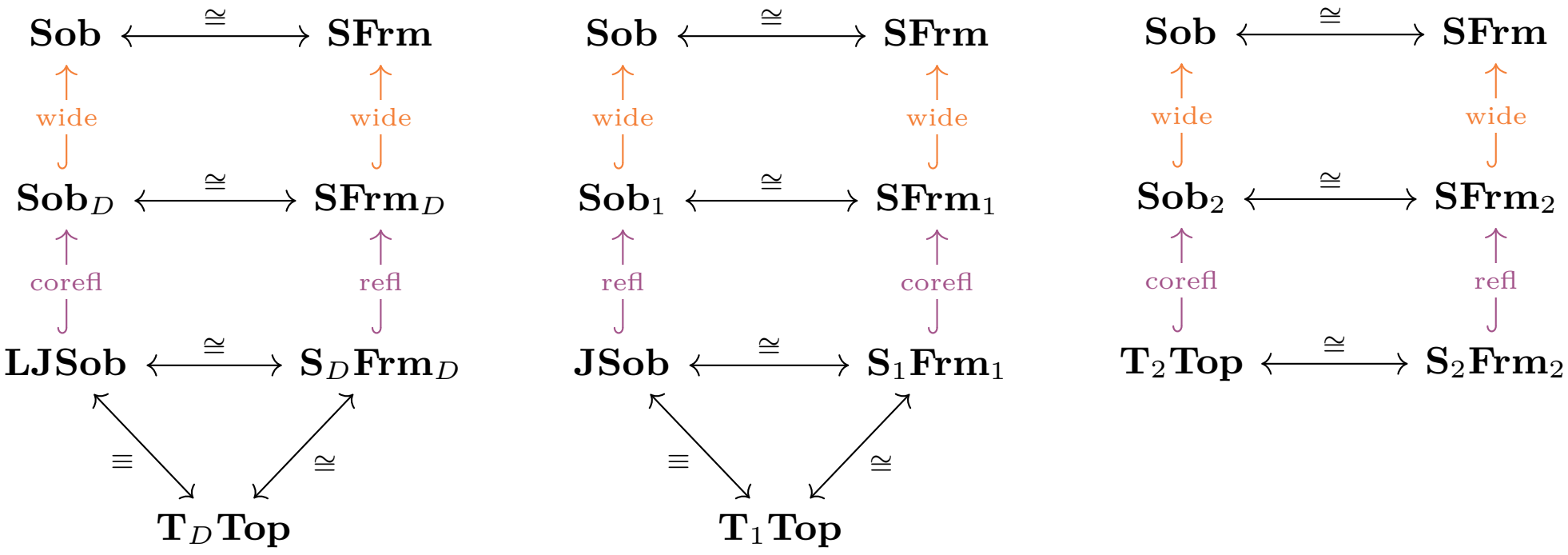
\begin{figure}[H]
\centering
\small
\[
\begin{tikzcd}[row sep=large, column sep={4em,between origins}]
\Sob \ar[rr, dequiv] && \SFrm\\
\SobTi[D] \ar[rr, dequiv] \ar[u,wide] && \SFrmTi[D] \ar[u, wide] \\
\LJSob \ar[rr, dequiv] \ar[u, corefl] && \TiSFrm[D] \ar[u, refl] \\
& \TiTop[D]  \ar[ru, dequiv'] \ar[lu, equiv]
\end{tikzcd}
\qquad
\begin{tikzcd}[row sep=large, column sep={4em,between origins}]
\Sob \ar[rr, dequiv] && \SFrm\\
\SobTi[1] \ar[rr, dequiv] \ar[u,wide] && \SFrmTi[1] \ar[u, wide] \\
\JSob \ar[rr, dequiv] \ar[u, refl] && \TiSFrm[1] \ar[u, corefl] \\
& \TiTop[1]  \ar[ru, dequiv'] \ar[lu, equiv]
\end{tikzcd}
\qquad
\begin{tikzcd}[row sep=large, column sep={4em,between origins}]
\Sob \ar[rr, dequiv] && \SFrm\\
\SobTi[2] \ar[rr, dequiv] \ar[u,wide] && \SFrmTi[2] \ar[u, wide] \\
\TiTop[2] \ar[rr, dequiv] \ar[u, corefl] && \TiSFrm[2] \ar[u, refl] \\
& \phantom{\TiTop[2]}
\end{tikzcd}
\]
\caption{The $T_i$-spatial reflections and coreflections of sober spaces via the classic duality.}
\label{fig:ti-jac-coreflections}
\end{figure}

The results of this subsection 
are summarized in \cref{fig:ti-jac-coreflections}, 
where we use the same notation as in the previous figures. Additionally, 
\begin{itemize}
\item
\begin{tikzcd}[cramped,column sep=large]
\cat{A} \ar[r, corefl] & \cat{B}
\end{tikzcd}
denotes that $\cat{A}$ is a coreflective subcategory of $\cat{B}$;
\item \begin{tikzcd}[cramped,column sep=large]
\cat{A} \ar[r, equiv] & \cat{B}
\end{tikzcd}
denotes that $\cat{A}$ and $\cat{B}$ are equivalent.
\end{itemize}

\begin{remark} \label{rem: BP}
For $i \in \{D,1,2\}$, instead of dualizing the $T_i$-spatial reflections via the classic duality, we can use the Banaschewski--Pultr duality (or Maruyama duality for $i \in \{1,2\}$). For example, starting with a $T_D$-space $X$, we can pass to the $T_D$-spatial frame $\Omega X$, apply the $T_i$-spatial reflection to obtain $\Omega \spec_i \Omega X$, and then return to $T_D$-spaces via $\spec_D$. The resulting space is
\[
\spec_D \Omega \spec_i \Omega X \cong \spec_i \Omega X \cong T_i X,
\] 
where the first homeomorphism holds because $\spec_i \Omega X$ is a $T_i$-space, hence a $T_D$-space, and the second follows from \cref{spec_iomega}. 
This construction yields the $T_i$-coreflection 
of a $T_D$-space, which sends $X$ to its subspace of $T_i$-points. 
\end{remark}

\subsection{\texorpdfstring{$T_i$}{Ti}-coreflections}

For $i = D$, the coreflection in \cref{rem: BP} is trivial since if $X$ is $T_D$, then $T_D X = X$. 
However, the identification $\spec_D \Omega X \cong T_D X$ holds for arbitrary $T_0$-spaces. Banaschewski and Pultr showed that $T_D$-spaces are coreflective in the category of $T_0$-spaces with $T_D$-maps. Their coreflector turns out to be precisely the assignment $X \mapsto T_D X$, so it can be obtained by extending the above construction to $T_0$-spaces. 
In fact, 
by working directly with $T_i$-points and $T_i$-maps, 
we can obtain $T_i$-coreflections for arbitrary topological spaces with $T_i$-maps (not just $T_0$-spaces). Moreover, by introducing $T_0$-points, we can also add the $T_0$-coreflection to the fold.
Recall that a subset of a topological space is \emph{saturated} provided it is an intersection of open sets.

\begin{definition}
\leavevmode
\begin{enumerate}[cref=definition]
\item A \emph{$T_0$-point} of a topological space $X$ is a point $x \in X$ such that $\{x\} = S \cap F$ for some saturated $S \subseteq X$ and closed $F \subseteq X$. We write $T_0 X$ for the set of $T_0$-points of $X$. \label{def:t0-point}
\item A continuous map $f \colon X \to Y$ is a \emph{$T_0$-map} if 
\[
x \in T_0 X \implies f(x) \in T_0 Y.
\]
Let $\TopTi[0]$ be the wide subcategory of $\Top$ consisting of $T_0$-maps.\label{def:TopTi-0}
\item Let $\TiTop[0]$ be the full subcategory of $\Top$ consisting of $T_0$-spaces.\label{def:TiTop-0}
\end{enumerate}
\end{definition}

As with $T_iX$ for $i=D,1,2$, we have:

\begin{lemma}\label{lem-t0-iff-t0x=x}
A topological space $X$ is a $T_0$-space iff $X = T_0 X$. In particular, $T_0 X$ is a $T_0$-space.
\end{lemma}

\begin{proof}
See \cite[Lem.~5.4(1)]{BR23} and its proof.
\end{proof}

For each $i \in \{0,D,1,2\}$, since every point in a $T_i$-space is a $T_i$-point, it is clear that $\TiTop$ is a full subcategory of $\TopTi$.

\begin{theorem} \label{ti-coreflection}
For $i \in \{0,D,1,2\}$,  $\TiTop$ is coreflective in $\TopTi$, with the coreflector given by $X \mapsto T_i X$.
\[\begin{tikzcd}[column sep=tiny]
\Top && \TopTi \ar[ll, wide'] \\
& \TiTop \ar[lu, full'] \ar[ru, corefl] 
\end{tikzcd}\]
\end{theorem}

\begin{proof}
Let $i\in\{0,D,1,2\}$ and $X \in \TopTi$. By \cref{lem:Ti-points-Ti-space}, $T_i X$ is a $T_i$-space for $i\in\{D,1,2\}$. By \cref{lem-t0-iff-t0x=x}, $T_0X$ is a $T_0$-space. Next, let $Y$ be a $T_i$-space and
$f\colon Y\to X$ a $T_i$-map.
Since every point of $Y$ is a $T_i$-point,
we have $f[Y]\subseteq T_iX$.
Therefore, $f$ factors uniquely through
the inclusion $\iota_X\colon T_iX \to X$
as $f=\iota_X\circ\overline{f},$ where $\overline{f}\colon Y\to T_iX$ is the corestriction, that is, the following diagram commutes:
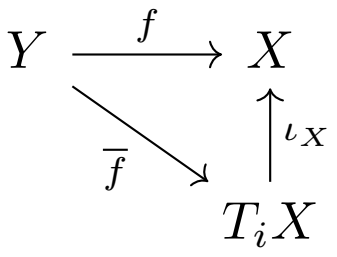
\[\begin{tikzcd}
Y \ar[r, "f"] \ar[rd, "\overline f"'] & X \\
& T_i X \ar[u, "\iota_X"']
\end{tikzcd}\]
Since $T_iX$ consists only of $T_i$-points,
$\overline{f}$ is a $T_i$-map. Moreover, $\iota_X$ is a $T_i$-map since
every point of $T_iX$ is a $T_i$-point of $X$.
Thus, $\iota_X$ satisfies the universal property
of a coreflection, yielding the result.
\end{proof}

We conclude this section by describing the above $T_i$-coreflections by utilizing the Skula, Alexandroff, companion, and $\theta$-topologies. 
For a topological space $X$, we recall that 
the {\em Alexandroff topology} on $X$ is the topology of saturated subsets of $X$,  
and the \emph{companion topology} 
is the topology generated by the closed sets of $X$. It is easy to see that the companion topology consists precisely of the closed sets of the Alexandroff topology. 
We also recall 
that the {\em $\theta$-closure} of $A \subseteq X$
is defined by
$$x \in \cl_\theta(A) \iff F \cap A \ne \varnothing \mbox{ for each closed set $F$ such that } x \in \intr F.$$ Then $A$ is {\em $\theta$-closed} if $\cl_\theta(A) = A$ and $A$ is {\em $\theta$-open} if its complement is $\theta$-closed. By \cite[Lem.~3]{Vel66}, $\theta$-open sets form a topology on $X$, which we refer to as the {\em $\theta$-topology} on $X$.

\begin{lemma}\label{ti-points-char}
Let $X$ be a topological space and $x \in X$.
\begin{enumerate}[cref=lemma]
\item $x$ is a $T_D$-point iff $x$ is isolated in the Skula topology.\label{td-point-iso-char}
\item $x$ is a $T_1$-point iff $x$ is isolated in the companion topology.\label{t1-point-iso-char}
\item $x$ is a $T_0$-point iff $x$ is isolated in the Skula topology of the Alexandroff topology on~$X$.\label{t0-point-iso-char}

\item $x$ is a $T_2$-point iff $x$ is isolated in the companion topology of the $\theta$-topology on $X$.\label{t2-point-iso-char}
\end{enumerate}
\end{lemma}

\begin{proof}
\tref{td-point-iso-char} and \tref{t1-point-iso-char} are immediate. 

\tref{t0-point-iso-char} Observe that $x$ is a $T_0$-point of $X$ iff $x$ is a $T_0$-point of the Alexandroff topology iff $x$ is a $T_D$-point of the Alexandroff topology. Now apply \tref{td-point-iso-char}.

\tref{t2-point-iso-char} By \tref{t1-point-iso-char}, it suffices to show that $x$ is a $T_2$-point of $X$ iff 
$\{x\}$ is closed in the $\theta$-topology. Suppose $x$ is a $T_2$-point. Let $y \neq x$. Then there exists $U \in \Omega X$ such that $x \in U$ and $y \in V := X \setminus \cl U$. So, $y \in \intr \cl V$ but $x \notin \cl V$, and hence $y \notin \cl_{\theta}(\{x\})$. Thus, $\{x\}$ is $\theta$-closed. Conversely, suppose $\{x\}$ is $\theta$-closed and let $x \neq y$. Then there exists a closed set $F$ such that $x \notin F$ and $y \in \intr F$. Therefore, $x \in U := X \setminus F$ and $y \notin \cl U$, and hence $x$ is a $T_2$-point.
\end{proof}

We thus arrive at the following, part of which is known
(see, e.g., \cite[Prop.~I-4.2]{PP12}, \cite[Thm.~13.4]{Wil70}, and \cite[Prop.~4.2]{FGS08}).

\begin{proposition}\label{prop: Skula and Alex}
Let $X$ be a topological space.
\begin{enumerate}[cref=proposition]
\item $X$ is $T_D$ iff the Skula topology is discrete.\label{TD-iff-Skula-discrete}
\item\label{T1-iff-Alexandroff-discrete}
$X$ is $T_1$ iff the Alexandroff topology is discrete iff the companion topology is discrete.
\item $X$ is $T_0$ iff the Skula topology of the Alexandroff topology 
is discrete.\label{T0-iff-Skula-Alexandroff-discrete}
\item \label{prop: theta top}
$X$ is $T_2$ iff the Alexandroff topology of the $\theta$-topology on $X$ is discrete 
iff the companion topology of the $\theta$-topology on $X$ is discrete.
\end{enumerate}
\end{proposition}

\begin{proof}
A space is $T_i$ iff every point is a $T_i$-point, and a topology is discrete iff every point is isolated. Thus, the results follow from \cref{ti-points-char}. For \tref{T1-iff-Alexandroff-discrete} and \tref{prop: theta top}, observe that the companion topology is discrete iff the Alexandroff topology is discrete. 
\end{proof}

We point out that, because of the dual equivalence of \cref{thm:DP}, the sober $T_i$-coreflections (for $i=D,1,2$) described in \cref{coreflectiveinSobi} have an exact pointfree analog: these are the $T_i$-spatial reflections of frames in \cref{c: td and t1 spatial reflection for frames,c: t2 spatial reflection for frames}. 
However, it is unclear how to obtain a pointfree generalization of \cref{ti-coreflection} (for $i=0,D,1,2$) in the language of frames because we do not even have an appropriate notion of a $T_i$-frame for $i \in \{0,D,1\}$. This will be remedied in the next section, where we use the MT-formalism to obtain a pointfree description of the coreflections of \cref{ti-coreflection} through the notion of discretization.

\section{\texorpdfstring{$T_i$}{Ti}-reflections of MT-algebras via discretization}
\label{sec:3}

As we saw in \cref{prop: Skula and Alex}, a topological space is $T_i$ iff the appropriate modification  of the topology is discrete. 
In this section, we study the discretization in detail, first for topological spaces, and then pointfreely utilizing the formalism of McKinsey--Tarski algebras (MT-algebras for short).
For each lower separation axiom, 
we construct a reflection of arbitrary MT-algebras into the corresponding $T_i$-algebras and show that, when restricting to  spatial MT-algebras, this reflection is dual to the topological $T_i$-coreflection.
In this sense, the MT-reflections give the desired pointfree generalization of the coreflections of \cref{ti-coreflection}.

\subsection{Basics of MT-algebras}

\begin{definition}[McKinsey--Tarski algebras]
\leavevmode
\begin{enumerate}[cref=definition]
\item An \emph{MT-algebra} is a pair $(M,\square)$, where $M$ is a complete boolean algebra and $\square$ is an interior operator on $M$, that is,
\[
\square 1=1,\qquad
\square(a\wedge b)=\square a\wedge \square b,\qquad
\square a\leq a,\qquad
\square a\leq \square\square a
\]
for all $a,b\in M$. 
\item An \emph{MT-morphism} $h\colon M\to N$ is a complete boolean homomorphism between MT-algebras satisfying
$h(\square a)\leq \square h(a)$
for every $a\in M$. 
\item \MT is the category of MT-algebras and MT-morphisms.\label{def:MT}
\end{enumerate}
\end{definition}

If it is clear from the context, we write simply $M$ for an MT-algebra $(M,\square)$. An element $a\in M$ is \emph{open} if $a=\square a$ and \emph{closed} if $a=\diamond a$, where $\diamond a :=\neg\square\neg a$. We write $\O M$ and $\C M$ for the collections of open and closed elements of $M$, respectively. 

\begin{remark}\label{rem:alt-mt}
We can alternatively think of MT-algebras as pairs $(M,L)$, where $M$ is a complete boolean algebra and $L$ is a subframe of $M$. Indeed, if $(M, \square)$ is an MT-algebra, then $\O M$ is a subframe of $M$. Conversely, if $(M,L)$ is such a pair then $$\square a = \bigvee\{b \in L \mid b \leq a\}$$ defines an interior on $M$ whose fixpoints are $L$. We will use these two forms interchangeably. 

On a similar note, a complete boolean homomorphism $h \colon  M \to N$  between MT-algebras is an MT-morphism iff $h[\O M] \subseteq \O N$. That is, MT-morphisms are exactly the complete boolean homomorphisms between the underlying boolean algebras that restrict to frame homomorphisms on the subframes of opens.
\end{remark}

For a topological space $X$, let $\P X$ denote the MT-algebra $(\P X,\Omega X)$. If $f\colon X\to Y$ is continuous, then the inverse image gives an MT-morphism.
This defines a contravariant functor $\P\colon \Top\to\MT$.
Conversely, for an MT-algebra $M$, let $\at M$ be the set of atoms of $M$. For $a\in M$, put 
\[
\eta(a)=\{x\in\at M\mid x\leq a\}.
\]
The collection $\eta[\O M]$ is a topology on $\at M$ and $\eta\colon M\to\P \at M$ is an onto MT-morphism. If $h\colon M\to N$ is an MT-morphism, then the left adjoint of $h$ restricts to a continuous map $\at h\colon \at N\to \at M$. Thus, $\at\colon \MT\to\Top$ is a contravariant functor. 

For $X\in\Top$ and $x\in X$, there is a continuous map $\xi\colon X\to\at \P X$ given by $\xi(x)=\{x\}$. 
We call an MT-algebra \emph{spatial} if its boolean reduct is atomic, and write $\SMT$\label{def:SMT} for the full subcategory of $\MT$ consisting of spatial MT-algebras. 
\begin{theorem}[{\cite[Sec.~3]{BR23}}] \ 
\label{dualadjunctionMT&Top}
\begin{enumerate}[cref=theorem]
\item For each topological space $X$,  $\xi\colon X\to\at \P X$ is a homeomorphism.
\item For each MT-algebra $M$, $\eta\colon M\to\P \at M$ is an isomorphism iff $M$ is spatial.
\label{thm-spatial-eta}
\item The functors $\P$ and $\at$ yield a dual adjunction between $\Top$ and $\MT$ with units $\xi\colon \mathbf 1_{\Top} \to \at \P$ and $\eta\colon \mathbf  1_{\MT} \to \P \at $. \label{eta-unit}
\item \label{duality of at and P} This adjunction restricts to a dual equivalence between $\Top$ and $\SMT$.
\end{enumerate}
\end{theorem}

\begin{remark}\label{rem:MT-spatialization}
Composing the functors $\at \colon \MT \to \Top$ and $\P \colon \Top \to \MT$ yields the {\em spatialization} functor $\P\at \colon \MT \to \SMT$ for MT-algebras, which is left adjoint to the inclusion functor. Thus, $\SMT$ is a reflective subcategory of $\MT$. The spatialization functor $\P\at$ is reminiscent of the spatialization functor $\Omega\spec$ for frames in \cref{rem:soberification}. 

On the other hand, composing the functors $\P \colon \Top \to \MT$ and $\at \colon \MT \to \Top$ doesn't yield a new construction on the space side since $X$ is homeomorphic to $\at\P X$ for each $X \in \Top$. Hence, unlike the soberification functor $\s = {\spec}  \Omega$ in \cref{rem:soberification}, the composition $\at \P$ is an equivalence.
\end{remark}

As mentioned above, the open elements of an MT-algebra form a frame and each MT-morphism $h \colon  M \to N$ restricts to a frame homomorphism $\O h \colon \O M \to \O N$. Consequently, this assignment is a covariant functor $\O \colon  \MT \to \Frm$. We point out that in the diagram below, we have $\Omega=\O\P$, but $\spec \O M$ and $\at M$ are not homeomorphic in general (see \cite[Ex.~4.9(2)]{BR23}).
\begin{figure}[H]
\[
\begin{tikzcd}[row sep=large]
\MT \ar[dr,"\at",shift left]\ar[rr, "\O"] && \Frm \ar[dl, shift left, "\spec"] \\
& \Top
\ar[ru, "\Omega",shift left] 
\ar[lu, "\P",shift left]
\end{tikzcd}
\]
\caption{Relating \Top, \MT, and \Frm.}\label{fig:MT-triangle}
\end{figure}

\subsection{Discretization of MT-algebras}\label{sec: discretization}

We now introduce the discretization of an MT-algebra, which 
will play a central role in the study of the $T_i$-reflections. 
To motivate the notion, we begin with the corresponding topological situation.
For a topological space, discretization often means replacing the given topology by the discrete topology on the same underlying set (see, e.g., \cite{AG16}). That is not the notion relevant here. Instead, we seek a largest discrete subspace determined by the original topology.

We first note that a topological space need not have a largest discrete subspace. In fact, 
as singletons are discrete, a space has a largest discrete subspace iff it is discrete. We therefore restrict attention to discrete subspaces that are open.

\begin{definition}
For a topological space $X$, let $\iso X$ denote the set of isolated points of~$X$. 
\end{definition}

Clearly $\iso X$ is discrete and it is easy to see that $\iso X$ is the largest open and discrete subspace of~$X$. 
However, the assignment $X \mapsto \iso X$ is not functorial on 
\Top
since a continuous map need not preserve isolated points. We thus strengthen the notion of a continuous map as follows.

\begin{definition}
A continuous map $f\colon X\to Y$ is \emph{open-discrete} if 
\[D \subseteq X \mbox{ open and discrete } \implies f[D] \subseteq Y \text{ is open and discrete.} \]
\end{definition}

Since $f$ preserves arbitrary unions, it is straightforward to see that a continuous map $f \colon X \to Y$ is open-discrete iff $$x \in \iso X \Longrightarrow f(x) \in \iso Y.$$
Examples of open-discrete maps include open maps.
However, not every open-discrete map is open, the embedding $\mathbb Q \hookrightarrow \mathbb R$ being an example (more generally, the embedding $X \hookrightarrow Y$ of any crowded subspace $X$ of $Y$ is open-discrete, but it is open only if $X$ is an open subspace of $Y$).

\begin{definition}
Let \TopIso be the wide subcategory of \Top consisting of open-discrete maps and let \DiscTop{} be the full subcategory of \Top consisting of discrete spaces.\label{def:TopIso} \label{def:DiscTop}
\end{definition}

It is clear that $\TopIso$ indeed forms a category since identity maps are open-discrete and so are compositions of open-discrete maps.
It is also clear that \DiscTop{} is a full subcategory of \TopIso.
By \cite{AG16}, the assignment $X \mapsto  \iso X$ and $f \mapsto f|_{\iso X}$ is a functor ${\TopIso \to \DiscTop}$ such that for all open-discrete $f \colon X \to Y$ the following diagram commutes
\[
\begin{tikzcd}
\iso X \ar[r, hook, "i_X"] \ar[d, "f|_{\iso X}"'] & X \ar[d, "f"] \\
\iso Y \ar[r, hook, "i_Y"'] & Y 
\end{tikzcd}
\]
where $i_X \colon  \iso X \to X$ is the subspace embedding. Moreover, if $Y$ is discrete, then each open-discrete map $f \colon Y \to X$ factors through $\iso X$. We thus arrive at the following: 

\begin{theorem} \label{thm:topiso-coreflective}
The functor $\TopIso \to \DiscTop$ is right adjoint to the inclusion functor $\DiscTop \hookrightarrow \TopIso$. Thus, \DiscTop is a coreflective subcategory of \TopIso, with $\iso$ being the coreflector.
\end{theorem}

We now generalize this result to the setting of MT-algebras, which provides a pointfree version of discretization. The dual notion of a subspace of a topological space is that of a \emph{relativization} of an MT-algebra $M$; that is, an interval $M_a=\{b \in M \mid 0 \le b \le a\}$, where $a \in M$,
which is also an MT-algebra whose open elements are
\[
\O M_a = \{a\wedge u \mid u\in \O M\}
\]
(see, e.g., \cite[p.~96]{RS63}).

\begin{definition}
Let $M$ be an MT-algebra and $a \in M$. 
\begin{enumerate}
\item $M$ is \emph{discrete} if $M=\O M$;
\item $a$ is \emph{discrete} if the relativization $M_a$ is discrete;
\item $a$ is \emph{open-discrete} if it is both open and discrete.
\end{enumerate}
Let
$
\delta_M=\bigvee\{a\in M \mid a \text{ is open-discrete}\}.
$
\end{definition}

\begin{lemma}\label{lem:dM-largest}
For $a \in M$, the following are equivalent:
\begin{enumerate}[cref=lemma]
\item $a$ is open-discrete;\label{lem:dM-largest-1}
\item every $b \le a$ is open;\label{lem:dM-largest-2}
\item $a \le \delta_M$.\label{lem:dM-largest-3}
\end{enumerate}
In particular, $\delta_M$ is the largest open-discrete element of $M$.
\end{lemma}

\begin{proof}
Most equivalences are immediate. We only prove 
\tref{lem:dM-largest-3}$\Rightarrow$\tref{lem:dM-largest-2}.  Let $b \le a$. Then $b \le \delta_M$, so
$
b=b\wedge \delta_M=\bigvee\{b\wedge c \mid c \text{ is open-discrete}\}.
$
Since $b\wedge c \le c$, each $b\wedge c$ is open. Hence, $b$ is open.
\end{proof}

\begin{remark}
\leavevmode
\begin{enumerate}[cref=remark]
\item If $M=\P X$ is a spatial MT-algebra, then
\[
\delta_M=\bigvee \{x\in \at M\mid x\in \O M\}=\iso X.
\]
Thus, $\delta_M$ is the pointfree analog of the subspace of isolated points. However, in general, $\delta_M$ may be strictly larger than the join of the open atoms. For example, if $M$ is a complete atomless boolean algebra and every element of $M$ is open, then $\delta_M=1$ while $\bigvee \at M=0$.\label{rem:d=iso}
\item Open-discrete elements cannot be recovered from the frame $\O M$ alone. To see this, first let $X = \{x\}$ be a singleton space and $M = \P X$. Then $\O M=\{\varnothing,X\}$ and $\delta_M = \iso X=\{x\}$. Next, let $Y = \{y_1, y_2\}$ be an indiscrete space and $N = \P Y$. Then $\O N=\{\varnothing,Y\}$, but $\delta_N = \iso Y = \varnothing$. 
Thus, $M$ and $N$ have isomorphic frames of open elements but different largest open-discrete elements. 
Therefore, open-discreteness depends on the embedding of the opens into the ambient MT-algebra, and is not definable in the language of frames.
\end{enumerate}
\end{remark}

\begin{definition}\label{def: MT discretization}
For an MT-algebra $M$, we call $M_{\delta_M}$ the \emph{discretization} of $M$. Let $\widehat{\delta}_M\colon M\to M_{\delta_M}$ be the corresponding \emph{discretization map} given by $\widehat{\delta}_M(a)=a\wedge \delta_M$ for each $a \in M$. 
When $M$ is clear from the context, we simply write $M_\delta$ and $\widehat{\delta}\colon M\to M_\delta$. 
\end{definition}

We next determine which MT-morphisms induce morphisms between the corresponding discretizations. As in the topological setting, this requires restricting the class of morphisms.
For each continuous map $f \colon X \to Y$, viewing the direct image map $f[-] \colon \P X \to \P Y$
as a left adjoint of $f^{-1} \colon \P Y \to \P X$, we see that $f$ is open-discrete iff the left adjoint of $f^{-1}$ preserves open-discrete elements.

\begin{definition}
We call an MT-morphism $h\colon M\to N$ \emph{open-discrete} if its left adjoint $h^*\colon N\to M$ maps open-discrete elements of $N$ to open-discrete elements of $M$.
\end{definition}

\begin{proposition}
An MT-morphism $h\colon M\to N$ is open-discrete iff $\delta_N\le h(\delta_M)$.
\label{lem:open-open-discrete-1}
\end{proposition}
\begin{proof}
If $\delta_N \le h(\delta_M)$, then $h^*(\delta_N)\le \delta_M$. Therefore, if $b$ is open-discrete in $N$, then $b \le \delta_N$, so $h^*(b) \le \delta_M$. Thus, $h^*(b)$ is open-discrete in $M$, and hence $h$ is open-discrete. Conversely, if $h$ is open-discrete, then since $\delta_N$ is open-discrete in $N$, we have that $h^*(\delta_N)$ is open-discrete in $M$. Thus, $h^*(\delta_N) \le \delta_M$, so $\delta_N \le h(\delta_M)$.
\end{proof}

\begin{example}\label{example:eta-not-open-discrete}
In general, $\eta \colon M \to \P\at M$ may not be open-discrete. To see this, let $B$ be a (nontrivial) complete atomless Boolean algebra and $\mathbf 2 = \{0,1\}$ the two-element boolean algebra. Consider the product $B\times\mathbf 2$ and view it as an MT-algebra $(M, L)$, where $M = B \times \mathbf 2$ and $L = \{0_M,1_M\}$. Then $\at M = \{(0_B,1)\}$, so $\P\at M \cong \mathbf 2$. 
Therefore, $\delta_{\P \at M} = 1_{\P \at M} \not\le 0_{\P \at M} = \eta(\delta_M)$, and hence $\eta$ is not open-discrete by \cref{lem:open-open-discrete-1}.
\end{example}

We next generalize open maps between topological spaces to open MT-morphisms and show that open-discrete morphisms are their appropriate generalization. 
A continuous map $f \colon X \to Y$
is open iff the left adjoint of $f^{-1}$ preserves open elements. This gives rise to the following:

\begin{definition}
We call an MT-morphism $h \colon M \to N$ \emph{open} provided $$a \in \O N \implies h^*(a) \in \O M.$$
\end{definition}

It is a standard fact in topology (see, e.g., \cite[p.~99]{RS63}) that a continuous map $f \colon  X \to Y$ is open iff $f^{-1}(\intr B) = \intr f^{-1}(B)$
for each $B \subseteq Y$. We have the following generalization of this result.

\begin{lemma}\label{lem:open-adjoint-preserves}
An MT-morphism $h\colon  M \to N$ is open iff $h(\square a) = \square h(a)$ for each $a \in M$.
\end{lemma}

\begin{proof}
($\Rightarrow$) Let $h$ be open and $a \in M$. Since $h$ is an MT-morphism, $h(\square a) \le \square h(a)$. For the reverse inequality, since $\square h(a) \leq h(a)$, we have $h^*(\square h(a)) \leq a$. Since $h$ is open, $h^*(\square h(a))$ is open, so $h^*(\square h(a)) \leq \square a$. Therefore, $\square h(a) \leq h(\square a)$, and hence $\square h(a) = h(\square a)$. 

($\Leftarrow$) Let $h(\square a)=\square h(a)$ for each $a \in M$. Let $u \in \O(N)$. We have $u \leq h(h^*(u))$, so $$u \leq \square h(h^*(u)) = h(\square h^*(u)).$$ Thus, $h^*(u) \leq \square h^*(u)$, and hence $h^*(u)$ is open, yielding that $h$ is open.
\end{proof}

In the next lemma we show that each open MT-morphism is open-discrete and also explore when the converse holds.

\begin{lemma}\label{lem:open-open-discrete}
Let $h\colon M\to N$ be an MT-morphism.
\begin{enumerate}[cref=lemma]
\item If $h$ is open, then $h$ is open-discrete.\label{lem:open-open-discrete-2}
\item If $M$ is discrete, then $h$ is open.\label{lem:open-open-discrete-3}
\item If $N$ is discrete, then $h$  is open-discrete iff $h$ is open.\label{lem:open-open-discrete-4}
\item MT-morphisms between discrete MT-algebras are open, and hence open-discrete.
\label{lem:open-open-discrete-5}
\end{enumerate}
\end{lemma}

\begin{proof}
\tref{lem:open-open-discrete-2} 
Suppose $h$ is open. 
Let $a\in N$ be open-discrete. 
Then $h^*(a)$ is open. To see that it is discrete, let $b\le h^*(a)$. 
Set $b'=b \wedge \neg \square b$. Then $\square b'=0$, and hence ${\square h(b')=h(\square b')=0}$ by \cref{lem:open-adjoint-preserves}. Moreover, $h(b') \wedge a$ is open since $a$ is open-discrete. Therefore, ${h(b') \wedge a \le \square h(b') = 0}$, which implies that $a \leq \neg h(b')=h(\neg b')$. Consequently,  
$h^*(a) \leq \neg b'$, so $b \leq \neg b' = \neg b \vee \square b$. Thus, $b \leq \square b$, and hence $b$ is open.

\tref{lem:open-open-discrete-3} Since $M$ is discrete, every element of $M$ is open. Thus, $h$ is open trivially.

\tref{lem:open-open-discrete-4} Suppose $N$ is discrete. By \tref{lem:open-open-discrete-2}, we only need to prove the left-to-right implication. Let $h$ be open-discrete,   
so the left adjoint $h^*$ preserves open-discrete elements. Since $N$ is discrete, every element of $N$ is open-discrete. Therefore, $h^*$ preserves open elements, and hence $h$ is open. 

\tref{lem:open-open-discrete-5} Apply \tref{lem:open-open-discrete-2} and \tref{lem:open-open-discrete-3}. 
\end{proof}

To see that 
open-discrete MT-morphisms induce MT-morphisms on discretizations, 
we require the following:

\begin{lemma}\label{prop:morphisms-to-rel}
Let $h\colon M\to N$ be an MT-morphism, $a\in M$, and $b\in N$. Then $b\le h(a)$ iff there exists a unique MT-morphism $\widetilde h\colon M_a\to N_b$ such that the following diagram commutes.
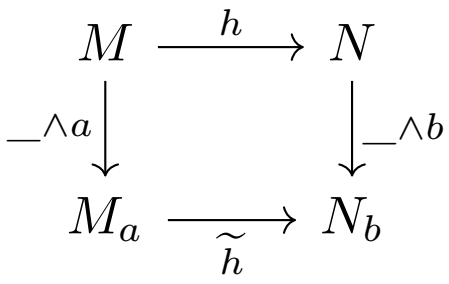
\[
\begin{tikzcd}
M \ar[d,"{\_}\wedge a"'] \ar[r,"h"] & N \ar[d,"{\_}\wedge b"]\\
M_a \ar[r,"\widetilde h"'] & N_b
\end{tikzcd}
\]
\end{lemma}
\begin{proof}
If $\widetilde h$ exists, then $b=\widetilde h(a)=\widetilde h(a\wedge a)=h(a)\wedge b$, and hence $b\le h(a)$.
Conversely, suppose that $b\le h(a)$. Define $\widetilde h\colon M_a\to N_b$ by $\widetilde h(c)=h(c)\wedge b$. 
Since $h$ preserves arbitrary joins and finite meets, the same holds for $\widetilde h$. Thus, $\widetilde h$ is a complete boolean homomorphism.
If $u\in \O M$, then $a\wedge u\in \O M_a$ and
$\widetilde h(a\wedge u)=h(a\wedge u)\wedge b=h(a)\wedge h(u)\wedge b=h(u)\wedge b\in \O N_b$.
Therefore, $\widetilde h$ is an MT-morphism making the diagram commute.
To prove uniqueness, let $h'\colon M_a\to N_b$ be another MT-morphism making the diagram commute. If $c\in M_a$, then $h'(c)=h'(c\wedge a)=h(c)\wedge b=\widetilde h(c)$. Thus, $h'=\widetilde h$.
\end{proof}

For an MT-morphism $h \colon M \to N$, define $\Delta h\colon M_{\delta_M}\to N_{\delta_N}$ 
by
$$\Delta h(a) = h(a) \wedge \delta_N$$ for all $a \leq \delta_M$.
Letting $a=\delta_M$ and $b=\delta_N$ in \cref{prop:morphisms-to-rel}, the condition $b\le h(a)$ becomes precisely the open-discrete condition by \cref{lem:open-open-discrete-1}, so we obtain: 

\begin{theorem}\label{thm: delta-on-morphisms}
If $h\colon M\to N$ is open-discrete, then $\Delta h\colon M_{\delta_M}\to N_{\delta_N}$ is an MT-morphism.
\end{theorem}

\begin{definition}
Let $\MTd$ be the wide subcategory of $\MT$ consisting of open-discrete MT-morphisms and let $\DiscMT$ be the full subcategory of $\MT$ consisting of discrete MT-algebras.\label{def:DiscMT}\label{def:MTd}
\end{definition}

Since identity morphisms between MT-algebras are open-discrete and so are compositions of open-discrete MT-morphisms, it is clear that $\MTd$ forms a category. By \cref{lem:open-open-discrete-5}, \DiscMT is a full subcategory of \MTd.

\begin{proposition}\label{p:delta-functor}
The assignment $M \mapsto M_{\delta_M}$ and $h \mapsto \Delta h$ is a functor $${\Delta \colon \MTd \to \DiscMT}.$$

\end{proposition}

\begin{proof}

By \cref{lem:dM-largest}, $\Delta M \in \DiscMT$. By \cref{thm: delta-on-morphisms}, if $h\colon M \to N$ is an $\MTd$-morphism, then $\Delta h$ is a $\DiscMT$-morphism. Let $M \in \MTd$. Then $\Delta \mathbf 1_M = \widehat \delta_M|_{\Delta M}$, where $\mathbf 1_M \colon M \to M$ is the identity morphism. Since 
$\widehat \delta_M(a) = a \wedge \delta_M = a$ for all $a \in \Delta M$, we have $\widehat \delta_M|_{\Delta M} = \mathbf 1_{\Delta M}$, so $\Delta \mathbf 1_M = \mathbf  1_{\Delta M}$. Let $h \colon M \to N$ and $g \colon N \to P$ be open-discrete MT-morphisms. For each $a \in M$,
\begin{align*}
(\Delta g \circ \Delta h) (a)
&= g(h(a) \wedge \delta_N) \wedge \delta_P\\
&= g(h(a)) \wedge g(\delta_N) \wedge \delta_P\\
&= g(h(a)) \wedge \delta_P\\
&= \Delta(g \circ h)(a).
\end{align*}
Thus, $\Delta$ preserves identities and composition, hence is a functor.
\end{proof}

\begin{theorem}\label{t: delta is reflector}
The functor $\Delta \colon \MTd\to \DiscMT$  is left adjoint to the inclusion functor $\DiscMT \hookrightarrow \MTd$. Thus, \DiscMT is a reflective subcategory of \MTd. 
\end{theorem}

\begin{proof}
Since $\Delta M \in \DiscMT$ and $\widehat \delta_M$ is open-discrete, it suffices to show that each open-discrete MT-morphism $h \colon M \to N$, where $N$ is discrete, factors uniquely through $\widehat\delta_M$, i.e., that $h = g \circ \widehat\delta_M$ for a unique $g \colon \Delta M \to N$. 
Letting $h\colon M\to N$ be such a morphism,
the diagram
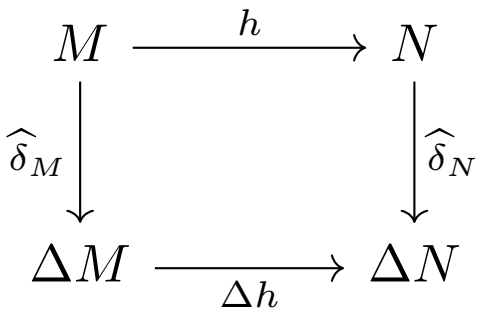
\[
\begin{tikzcd}[sep=large]
M \ar[r,"h"] \ar[d,"\widehat\delta_M"'] & N \ar[d,"\widehat\delta_N"]\\
\Delta M \ar[r,"\Delta h"'] & \Delta N
\end{tikzcd}
\]
commutes by \cref{p:delta-functor}. Since $N$ is discrete, $\delta_N=1_N$, so 
$\widehat \delta_N=\mathbf 1_N$. Therefore, $h = \Delta h \circ \widehat \delta_M$. 
It remains to show that for any MT-morphism $g\colon\Delta M\to N$, if $h = g \circ \widehat \delta_M$ then $g = \Delta h$. Indeed, 
for each $a\in\Delta M$, we have
\[
g(a)=g(\widehat \delta_M(a))=h(a)=\Delta h(\widehat \delta_M(a))=\Delta h(a).
\]
Thus, $g=\Delta h$.
\end{proof}

\begin{definition}
Let $\SMTd$ be the full subcategory of \MTd and let \DiscSMT be the full subcategory of \DiscMT each consisting of spatial MT-algebras.
\label{def:SMTd}\label{def:DiscSMT}
\end{definition}

Since relativizations of spatial MT-algebras are spatial, the following is immediate from \cref{t: delta is reflector}. 

\begin{corollary}\label{cor:MT-reflective}
The category \DiscSMT is a reflective subcategory of \SMTd, and the reflector is given by $\Delta \colon \SMTd\to\DiscSMT$.
\end{corollary}
\begin{remark}\label{rem:iso-reflection-from-mt}
Passing to spaces via MT-duality (see \cref{dualadjunctionMT&Top}), if $X$ is a topological space then
$
\Delta \P X = \P\iso X
$
(see \cref{rem:d=iso}). We show that if $f\colon X\to Y$ is an open-discrete map, then the dual of $\Delta f^{-1}$ is the restriction
$
f|_{\iso X}\colon\iso X\to\iso Y
$. 
Letting $h=f^{-1}$, we have $\at h = \xi(f)$ by \cref{dualadjunctionMT&Top}. Since the left adjoint of $\Delta h\colon\P\iso Y\to\P\iso X$ sends $\{x\}$ to $\{f(x)\}$ for each $x\in\iso X$, we obtain $\at \Delta h = \xi(f|_{\iso X})$.  
Thus, \cref{thm:topiso-coreflective} is a direct consequence of \cref{cor:MT-reflective}.
\end{remark}

\begin{remark}
It is a consequence of \cref{eta-unit,rem:MT-spatialization} that $\DiscSMT$ is a reflective subcategory of $\DiscMT$ because $\eta$ is open-discrete for discrete MT-algebras.
However, unlike \cref{cor:MT-reflective}, $\SMTd$ is not a reflective subcategory of $\MTd$ because $\eta$ is not open-discrete in general (see \cref{example:eta-not-open-discrete}). 
\end{remark}

\begin{figure}[H]
\[
\begin{tikzcd}
\MT\\
\MTd \ar[u, wide] &  \ar[ul, full', bend right] \ar[l, refl'] \DiscMT \\ 
\SMTd \ar[u, full] & \ar[l, refl'] \DiscSMT \ar[u,refl]
\end{tikzcd}
\]
\caption{Discretization of MT-algebras and its restriction to spatial MT-algebras.}\label{figure:disc}
\end{figure}
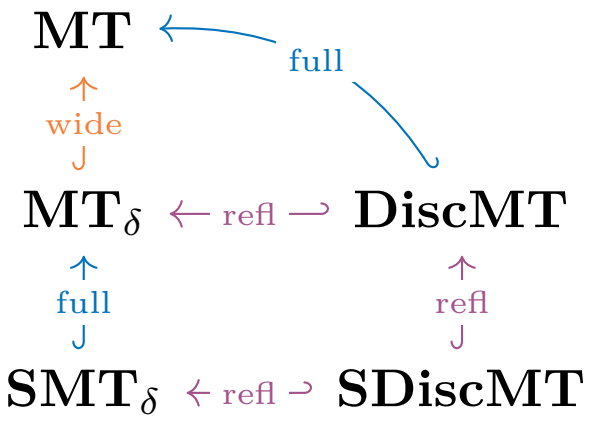

Combining the results of 
this subsection, we arrive at 
the diagram in \cref{figure:disc}, where we use the same notation as in the previous figures. For the reader's convenience, the categories of MT-algebras considered in this paper are listed in \cref{table:MT-algebras} at the end of the paper.

\subsection{\texorpdfstring{$T_i$}{Ti}-reflections of MT-algebras} \label{sec: reflections}

For an MT-algebra $M$, recall that $\O M$ is the frame of open elements and $\C M$ the coframe of closed elements of $M$. Also recall that $a \in M$ is {\em saturated} if it is a meet from $\O M$. We let $\Sat M$ denote the coframe of saturated elements of $M$. We have the following generalization of \cref{def:ti-points,def:t0-point}.

\begin{definition} \label{def: ti-elements}
We call $a \in M$
\begin{enumerate}
\item a \emph{$T_0$-element} if $a = s \wedge c$, where $s \in \Sat M$ and $c \in \C M$;
\item a \emph{$T_D$-element} if $a = u \wedge c$, where $u \in \O M$ and $c \in \C M$;
\item a \emph{$T_1$-element} if $a \in \C M$;
\item a \emph{$T_2$-element} if $a = \bigwedge\{\diamond u \mid a \leq u \in \O M\}$.
\end{enumerate}
For $i \in \{0,D,1,2\}$, let $\mathcal T_i M$ be the collection of $T_i$-elements of $M$.
\end{definition}

Observe that $\mathcal T_2 M \subseteq \mathcal T_1 M \subseteq \mathcal T_DM  \subseteq \mathcal T_0 M$.

\begin{lemma} \label{lem: subsemilattice}
Let $M$ be an MT-algebra. For each $i\in \{0,D,1,2\}$, the collection $\mathcal T_i M$ is closed under finite meets.
\end{lemma}

\begin{proof}
This is obvious for $i\in \{0,D,1\}$ since $\O M$, $\C M$, and $\Sat M$ are closed under finite meets. For $i=2$, since $1 \in \mathcal T_2M$, it is enough to show that $\mathcal T_2M$ is closed under binary meets. Let $a,b \in \mathcal T_2M$. Then $a = \bigwedge\{\diamond u \mid a \leq u \in \O M\}$ and $b = \bigwedge\{\diamond v \mid b \leq v \in \O M\}$. Therefore, since $\diamond(u \wedge v) \le \diamond u \wedge \diamond v$, we obtain 
\begin{align*}
a \wedge b &\leq \bigwedge\{\diamond w \mid a \wedge b \leq w \in \O M\}\\
&\leq \bigwedge\{\diamond (u \wedge v) \mid a \leq u \in \O M \text{ and } b \leq v \in \O M\}\\
&\leq \bigwedge\{\diamond u \wedge \diamond v \mid a \leq u \in \O M \text{ and } b \leq v \in \O M\}\\
&= \bigwedge\{\diamond u \mid a \leq u \in \O M\} \wedge \bigwedge \{\diamond v \mid b \leq v \in \O M\}\\ 
&=  a \wedge b,
\end{align*}
concluding the proof.
\end{proof}

\begin{definition} 
For $i \in \{0,D,1,2\}$, let $\O_i M$ be the subframe of $M$ generated by $\mathcal T_i M$.
\end{definition}

By \cref{lem: subsemilattice}, $\mathcal T_i M$ join-generates $\O_i M$. 

\begin{definition}[{\cite{BR23}}]
For $i \in \{0,D,1,2\}$, we call $M$ a {\em $T_i$-algebra} if $\mathcal T_i M$ join-generates~$M$.
\end{definition}

The following is immediate, yielding a characterization of $T_i$-algebras via discretization.

\begin{proposition} \label{prop:char-ti-algebra}
For an MT-algebra $M$ and $i \in \{0,D,1,2\}$, the following are equivalent:
\begin{enumerate}
\item $M$ is a $T_i$-algebra.
\item $M = \O_i M$. 
\item The MT-algebra $(M,\O_i M)$ is discrete.
\end{enumerate}
\end{proposition}

\begin{definition}\label{def:TiMT}
For $i \in \{0,D,1,2\}$, let $\TiMT$ be the full subcategory of $\MT$ consisting of $T_i$-algebras.
\end{definition}

\begin{lemma}\label{l: mt morphisms preserve ti elements}
For $i \in \{0,D,1,2\}$, each MT-morphism $h\colon M\to N$ sends $T_i$-elements to $T_i$-elements.
\end{lemma}
\begin{proof}
Suppose $h \colon M \to N$ is an MT-morphism. Since $h$ sends open elements to open elements and is a complete boolean homomorphism, $h$ sends $T_i$-elements to $T_i$-elements for $i \in \{0,D,1\}$.
We show that $h$ sends $T_2$-elements to $T_2$-elements. 
Let $a \in M$ be a $T_2$-element, so $a = \bigwedge\{\diamond u \mid a \leq u \in \O M\}$. Then
\begin{align*}
h(a) &= h\left(\bigwedge \{\diamond u \mid a \leq u \in \O M\}\right) = \bigwedge\{h(\diamond u) \mid a \leq u \in \O M\} \\ & \ge \bigwedge\{\diamond h(u) \mid a \leq u \in \O M\} \ge \bigwedge \{\diamond v \mid h(a) \leq v \in \O N\} \ge h(a).
\end{align*}
Therefore, $h(a)=\bigwedge \{\diamond v \mid h(a) \leq v \in \O N\}$, and hence $h(a)$ is a $T_2$-element of $N$.
\end{proof}

By the above lemma, if $f\colon M\to N$ is an MT-morphism between MT-algebras $M$ and $N$, then $f$ is an MT-morphism between the MT-algebras $(M,\O_i M)$ and $(N,\O_i N)$.

\begin{definition}
For $i \in \{0,D,1,2\}$, an MT-morphism $f\colon M\to N$ is called {\em $T_i$-open-discrete} if 
it is an open-discrete morphism between the MT-algebras $(M,\O_i M)$ and $(N,\O_i N)$.
Let $\MTdi$ be the category of MT-algebras and $T_i$-open-discrete MT-morphisms.\label{def:MTdi}
\end{definition}

It is obvious that $\MTdi$ indeed forms a category.

\begin{definition}
Let $i \in \{0,D,1,2\}$.
\begin{enumerate}[cref=definition]
\item 
For an MT-algebra $M$, we say that $a \in M$ is \emph{$T_i$-discrete} if it is a discrete element of the MT-algebra $(M,\O_i M)$, and {\em $T_i$-open-discrete} if it is an open-discrete element of $(M,\O_i M)$.
\item For an MT-algebra $M$, let $\delta_{i}^M = \bigvee\{a\in M \mid a \text{ is $T_i$-open-discrete}\}$ and $\Delta_i M = M_{\delta_i^M}$.  \label{def:delta-i}
We write $\delta_i$ when $M$ is clear from the context.
\end{enumerate}
\end{definition}

\begin{remark}\label{r: delta greatest ti open discrete}
\leavevmode
\begin{enumerate}[cref=remark]
\item \label{r delta ti 1} 
Let $M$ be an MT-algebra. Applying \cref{lem:dM-largest} to $(M, \O_iM)$ yields that $\delta_i$ is the largest $T_i$-open-discrete element of $M$. 
\item 
Every $T_i$-open-discrete element is $T_i$-discrete by definition. The converse fails. Indeed, consider an indiscrete topological space $X$ with at least two points. Then $\{x\}$ is a $T_i$-discrete element of $\P X$.
However, $\{x\}$ is not $T_i$-open-discrete because $\P X$ has no proper $T_i$-elements.
\item
\label{r delta ti 2}
An MT-morphism $h \colon M \to N$ is $T_i$-open-discrete iff $h^* \colon N \to M$ preserves $T_i$-open-discrete elements.
By \tref{r delta ti 1} and \cref{lem:open-open-discrete-1}, this is equivalent to $\delta_i^N \leq h(\delta_i^M)$.

\item A continuous map $f \colon X \to Y$ is a $T_i$-map iff the MT-morphism $f^{-1} \colon \P Y \to \P X$ is $T_i$-open-discrete. 
To see this, recall that $T_i X$ and $T_i Y$ are the sets of $T_i$-points of $X$ and $Y$, respectively. Then $f$ is a $T_i$-map iff $f[T_i X] \subseteq T_i Y$, which is equivalent to $T_i X \subseteq f^{-1}[T_i Y]$. Since $T_i X$ and $T_i Y$ are precisely the isolated points of the topological spaces $(X, \O_i \P X)$ and $(Y, \O_i \P Y)$, the last condition is equivalent to the MT-morphism $f^{-1}$ being $T_i$-open-discrete.
\end{enumerate}
\end{remark}

\begin{theorem}\label{t: ti reflective of mti}
For each $i \in \{0,D,1,2\}$, $\TiMT$ is a reflective subcategory of $\MTdi$, and the reflector is given by $\Delta_i \colon \MTdi \to \TiMT$. 
\end{theorem}
\begin{proof}
By \cref{lem:open-open-discrete-5,prop:char-ti-algebra}, each MT-morphism between $T_i$-algebras is $T_i$-open-discrete. Therefore, $\TiMT$ is a full subcategory of $\MTdi$. 
To show that it is reflective, let $M$ be an MT-algebra. 
Then $\Delta_i M = M_{\delta_i}$ is a $T_i$-algebra
since $\delta_i$ is open-discrete in $(M,\O_i M)$, so $a \in \O_i M$ for each $a \le \delta_i$ by \cref{lem:dM-largest}. The relativization map $\widehat{\delta_i}\colon M \to\Delta_iM$ is 
$T_i$-open-discrete by \cref{lem:open-open-discrete-1}. Moreover, each $T_i$-open-discrete MT-morphism $f\colon M\to N$, where $N$ is a $T_i$-algebra factors uniquely through $\Delta_iM$ by \cref{t: delta is reflector}. Thus, $\TiMT$ is a reflective subcategory of $\MTdi$.
\end{proof}

\begin{definition}
For $i \in \{0,D,1,2\}$,
\begin{enumerate}[cref=definition]
\item let $\SMTdi$ be the full subcategory of \MTdi consisting of spatial MT-algebras; \label{def:SMTdi}
\item let $\STiMT$ be the full subcategory of $\TiMT$ consisting of spatial $T_i$-algebras. \label{def:STiMT}
\end{enumerate} 
\end{definition}

We have the following consequence of \cref{t: ti reflective of mti} for spatial $T_i$-algebras.

\begin{corollary}\label{cor:spatial Ti}
Let $i \in \{0,D,1,2\}$. 
\begin{enumerate}[cref=corollary]
\item $\STiMT$ is a reflective subcategory of $\SMTdi$, and the reflector is given by $\Delta_i$.\label{cor:spatial Ti-1}
\item $\STiMT$ is a reflective subcategory of $\TiMT$, and the reflector is given by $\P\at$.\label{cor:spatial Ti-2}
\item $\STiMT$ is a reflective subcategory of $\MTdi$, and the reflector is given by $\P\at \Delta_i$.\label{cor:spatial Ti-3}
\end{enumerate} 
\end{corollary}

\begin{proof}
\tref{cor:spatial Ti-1} If $M$ is a spatial MT-algebra, then $\Delta_i M$ is spatial because relativizations of spatial MT-algebras are spatial. Thus, \cref{t: ti reflective of mti} restricts to these categories. 

\tref{cor:spatial Ti-2} If $M$ is $T_i$, then $\at M$ is a $T_i$-space by \cite[Sec.~5--7]{BR23}, so $\P\at M$ is a spatial $T_i$-algebra. Hence, the spatialization reflector (see \cref{rem:MT-spatialization}) restricts to these categories.

\tref{cor:spatial Ti-3} Compose the reflector of \cref{t: ti reflective of mti} with the one of \tref{cor:spatial Ti-2}.
\end{proof}

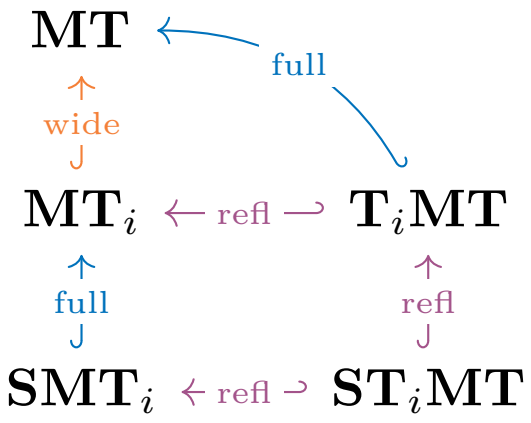
\begin{figure}[H]

\[
\begin{tikzcd}
\MT\\
\MTdi \ar[u, wide] &  \ar[ul, full', bend right] \ar[l, refl'] \TiMT \\ 
\SMTdi \ar[u, full] & \ar[l, refl'] \STiMT[i] \ar[u,refl]
\end{tikzcd}
\]
\caption{$T_i$-reflection 
($i \in \{0,D,1,2\}$) and its restriction to spatial MT-algebras}\label{figure:MT-reflections-b}
\end{figure}

\begin{remark}
A similar argument to that in \cref{rem:iso-reflection-from-mt} yields  that \cref{ti-coreflection} is an immediate consequence of \cref{cor:spatial Ti-1}.
\end{remark}
The reflections of this subsection are summarized in \cref{figure:MT-reflections-b}, where we use the same notation as in the previous figures. 

We point out that a key difference from the frame-theoretic perspective in \cref{sec: sp ref frm} is that instead of obtaining $T_i$-spatial reflections, we obtain $T_i$-reflections of MT-algebras, without any spatiality assumption. As we will see in the next section, $T_i$-spatial reflections are obtained 
by composing the spatialization 
with the $T_i$-reflection.

\section{\texorpdfstring{$T_i$}{Ti}-spatial reflections}
\label{sec:spatial-ti-reflections}

In \cref{sec: sp ref frm}, we developed $T_i$-spatial reflections for frames for $i=D,1,2$. We now show that the formalism of MT-algebras is even more suitable for such $T_i$-spatial reflections. Indeed, the MT-formalism will allow us to add $T_0$ to the mix, as well as to show that the $T_i$-spatial reflection is the same as the spatial $T_i$-reflection in \cref{cor:spatial Ti-3}, obtained via the $T_i$-reflection followed by the spatial reflection.

\subsection{\texorpdfstring{$T_i$}{Ti}-spatial reflections  of MT-algebras}
\label{subsec:ti-spatial-reflection}

\begin{definition}
For $i \in \{0,D,1,2\}$, a \emph{$T_i$-atom} of an MT-algebra is an atom that is a $T_i$-element. We write $\at_i M$ for the set of $T_i$-atoms of an MT-algebra $M$.
\end{definition}

Observe that $\at_2 M \subseteq \at_1 M \subseteq \at_D M \subseteq \at_0 M$.
A $T_i$-atom of an MT-algebra $M$ is necessarily a $T_i$-point of $\at M$, but the converse need not hold. This is similar to 
what happens in 
\cref{rem: speci}, but the counterexample for MT-algebras is simpler because the formalism of MT-algebras is more expressive.

\begin{example}
Consider the MT-algebra $M = (B\times\mathbf 2,\{0_M,1_M\})$ in \cref{example:eta-not-open-discrete}.
Then, for each $i\in\{0,D,1,2\}$, the only $T_i$-elements of $M$ are
$0_M$ and $1_M$.
Since $B$ is atomless, $M$ has exactly one atom, namely $a=(0_B,1)$.
As $0_M \neq a \neq 1_M$, we have $\at_i M=\varnothing$.
On the other hand, $\at M=\{a\}$ is a singleton space,
so $T_i(\at M)=\{a\}$.
Thus, a $T_i$-point of $\at M$ need not be a
$T_i$-atom of $M$.
\end{example}

\begin{proposition}\label{natural adjunction for ti spaces}
For $i \in \{0,D,1,2\}$,
there is a dual adjunction between $\MT_i$ and $\TiTop$, which restricts to a dual equivalence between $\STiMT$ and $\TiTop$. 
\end{proposition}

\begin{proof}
The categories $\STiMT$ and $\TiTop$ are full subcategories of the categories of fixpoints of $\at:\MT\leftrightarrows\Top:\P$, and so the dual adjunction restricts and co-restricts to a dual equivalence between $\STiMT$ and $\TiTop$. We compose the adjunction from \cref{cor:spatial Ti-2} with this dual equivalence. 
\end{proof}

The unit of the adjunction in \cref{cor:spatial Ti-3} is given by composing the units of the adjunctions in \cref{t: ti reflective of mti} and \cref{cor:spatial Ti-2}. Thus, this unit is given by the composition
\[\begin{tikzcd}
M \ar[rr, bend right, "\eta_i"] \ar[r, "\widehat \delta_i"] & \Delta_i M \ar[r, "\eta"] &  \P \at \Delta_i M.
\end{tikzcd}\]
The following lemma provides a more concrete description of this map.

\begin{lemma}\label{l: etai concretely}
For $i \in \{0,D,1,2\}$ and an MT-algebra $M$, 
\begin{enumerate}[cref=lemma]
\item \label{etai concretely 1}$\at_i M = \at \Delta_i M$.
\item \label{etai concretely 2}$\eta_i(a) = \{x\in \at_i M \mid x\leq a\}$ for all $a\in M$.
\end{enumerate}

\end{lemma}
\begin{proof}
\tref{etai concretely 1}
Let $a\in \at_i M$, so $a$ is a $T_i$-element and $M_a = \{0,a\}$. Therefore, $a$ is $T_i$-open-discrete, so $a \le \delta_i$, and hence $a \in \at \Delta_i M$. Conversely, if $a \in \at \Delta_i M$, then $a\le \delta_i$, so $a \in \O_i M$. Since $a$ is an atom of $\Delta_i M$, it is an atom of $M$. Thus, from $a \in \O_i M$ it follows that $a \in \mathcal T_iM$, and hence 
$a \in \at_i M$.

\tref{etai concretely 2}
For $a\in M$, we have
\begin{align*}
\eta(\widehat{\delta_i}(a))& =\eta(a\wedge \delta_i)& &\text{ by definition of $\widehat{\delta_i}$}\\
&= \{x\in \at M\mid x\leq \delta_i\text{ and }x\leq a\}& &\text{ by definition of $\eta$}\\
&=\{x\in \at M\mid x\in \at_i M\text{ and }x\leq a\}& &\text{ by \tref{etai concretely 1}}.\qedhere
\end{align*}
\end{proof}

\begin{remark}\label{r: ati concretely}
We can use \cref{l: etai concretely} to provide a concrete description of the adjunction in \cref{natural adjunction for ti spaces}. Recall that this adjunction is obtained via the following composition.

\begin{equation*}
\begin{tikzcd}[column sep=3.5em]
\MTdi
\arrow[r, "\Delta_i", shift left=2]  
&
\TiMT 
\arrow[l, hook', shift left=2]
\arrow[r, "\P \at", shift left=2]
\ar[l,phantom,"\dashv"{rotate=-90,anchor=center}]
&
\STiMT
\arrow[l, hook', shift left=2,swap]
\arrow[r, "\at", shift left=2]
\ar[l,phantom,"\dashv"{rotate=-90,anchor=center}]
&
\TiTop^{\mathsf{op}}
\arrow[l, "\P ", shift left=2]
\ar[l,phantom,"\dashv"{rotate=-90,anchor=center}]
\end{tikzcd}
\end{equation*}
\begin{enumerate}[cref=remark]
\item The left adjoint is defined on objects as $M\mapsto \at \P \at \Delta_i M$. By \cref{duality of at and P}, the latter is isomorphic to $\at \Delta_i M$, which is equal to $\at_i M$ by \cref{etai concretely 1}. Identifying the isomorphic structures $\at \P \at \Delta_i M\cong \at_i M$ for every MT-algebra $M$ yields that the action on morphisms is $f\mapsto f^*$. \label{r: ati concretely-1}
\item  The right adjoint simply acts as $\P$ on both objects and morphisms.
\item For a $T_i$-space $X$, the counit $\xi_i\colon X\to \at_i \P X$ is the corestriction of $\xi\colon X\to \at \P X$ to $T_i$-atoms, which is a well-defined homeomorphism since $X$ is $T_i$.
\item For an MT-algebra $M$, identifying $\at \P \at \Delta_i M\cong \at_i M$, the unit is described concretely as the map $\eta_i\colon M\to \P \at_i M$, as seen in \cref{etai concretely 2}.
\end{enumerate}
\end{remark}

The concrete description of $\eta_i$ in \cref{l: etai concretely} also gives a further characterization of the objects in $\STiMT$, which we give in \cref{p: ti and spatiality}.
\begin{definition}
Let $i \in \{0,D,1,2\}$.  We call an MT-algebra {\em $T_i$-spatial} if it is isomorphic to $\P X$ for some $T_i$-space $X$.
\end{definition}

Observe that an MT-algebra is $T_i$-spatial iff there exists a $T_i$-atom below every nonzero element.

\begin{theorem}\label{p: ti and spatiality}
For $i \in \{0,D,1,2\}$ and an MT-algebra $M$, the following are equivalent.
\begin{enumerate}[cref=proposition]
\item $\eta_i:M\to \P \at_i M$ is an MT-isomorphism;\label{p:ti-spat-1}
\item $M$ is $T_i$-spatial;\label{p:ti-spat-2}
\item $M$ is $T_i$ and spatial.\label{p:ti-spat-3}
\end{enumerate}
\end{theorem}

\begin{proof}
\tref{p:ti-spat-1}$\Rightarrow$\tref{p:ti-spat-2} If $\eta_i$ is an MT-isomorphism, then $M$ is isomorphic to $\P\at_iM$, so
$M$ is $T_i$-spatial. 

\tref{p:ti-spat-2}$\Rightarrow$\tref{p:ti-spat-3} This is clear. 

\tref{p:ti-spat-3}$\Rightarrow$\tref{p:ti-spat-1}
Since $M$ is $T_i$, every atom is a $T_i$-atom, so $\eta_i=\eta$. Because $M$ is spatial, $\eta$ is an MT-isomorphism (see \cref{thm-spatial-eta}). Thus, $\eta_i$ is an MT-isomorphism.
\end{proof}

\subsection{Comparison to \texorpdfstring{$T_i$}{Ti}-spatial reflections of frames}\label{subsection: ti spatial reflection of frame}

We conclude by showing that for $i=D,1,2$ the functor $\O \colon \MT \to \Frm$ restricts to yield an equivalence  $\STiMT \cong \TiSFrm$. As a consequence, we obtain that the dualities of \cref{BP-duality,t2-duality} can be proven via MT-algebras. We also compare the adjunctions $\P:\TiTop\leftrightarrows\KMTTi:\at_i$ and $\Omega:\TiTop\leftrightarrows \FrmTi:\spec_i$ using a notion of morphism between adjunctions (see \cite{KS74}).

Let $M$ be an MT-algebra and $\O M$ its frame of opens. Taking into account the well-known connection between completely prime filters and prime elements of a frame (see, e.g., \cite[p.~14]{PP12}), it follows from \cite[Prop.~4.8]{BR23} 
that there is a continuous map $\theta\colon \at M\to \spec \O M$ given by
\begin{align*}
x \mapsto \bigvee \{a\in \O M\mid x\nleq a\}.
\end{align*}

\begin{proposition}[{\cite[Thm.~5.5]{BR+25}}]
\label{l: td atoms and covered primes}
If $M$ is a $T_0$-algebra, the map $\theta$
restricts and co-restricts to a homeomorphism $\theta_D\colon \at_D M\cong\spec_D\O M$.
\end{proposition}

We next prove 
\cref{l: td atoms and covered primes} for $i \in \{1,2\}$. Recall that a $T_1$-prime of a frame $L$ is a coatom of $L$ (see \cref{def:t1-prime}).

\begin{lemma}
\label{l: an atom is either in an open or its complement}
Let $M$ be a $T_0$-algebra.
\begin{enumerate}[cref=lemma]
\item 
$x \in M$ is an atom of $M$ iff 
for every $a\in \O M$, 
$x\le a$ iff $x\nleq \neg a$.\label{l: an atom is either in an open or its complement-1}
\item $u \in \O M$ is a coatom of $M$ iff $u$ is a $T_1$-prime of $\O M$.\label{l: an atom is either in an open or its complement-2}
\end{enumerate}
\end{lemma}

\begin{proof}
For \tref{l: an atom is either in an open or its complement-1}, see \cite[Lem.~5.3]{BR+25}. We prove \tref{l: an atom is either in an open or its complement-2}. One implication is clear. For the other, let $u$ be a $T_1$-prime of $\O M$. For every $v \in \O M$, we have $$\neg u \leq v \iff u \vee v=1 \iff v \nleq u \iff \neg u \nleq \neg v.$$ By \tref{l: an atom is either in an open or its complement-1}, $\neg u$ is an atom of $M$, and hence $u$ is a coatom of $M$. 
\end{proof}

\begin{lemma}\label{l: theta x is int neg x}
Let $M$ be a $T_0$-algebra and $x\in \at M$.
\begin{enumerate}[cref=lemma]
\item \label{theta 2}$\theta(x)=\square \neg x$;
\item \label{theta 2'} $a\leq \theta(x)$ iff $x\nleq a$ for every $a\in \O M$;
\item \label{theta 3} $\theta(x)$ is a $T_1$-prime iff $\theta(x)=\neg x$;
\item \label{theta 4} $\theta(x)$ is a $T_1$-prime iff $x$ is a $T_1$-atom.
\end{enumerate}
\end{lemma}
\begin{proof}
\tref{theta 2} By \cref{l: an atom is either in an open or its complement}, $$\theta(x) = \bigvee \{a\in \O M\mid x\nleq a\} = \bigvee \{a\in \O M\mid x\le \neg a\} = \bigvee \{a\in \O M\mid a\le \neg x\} =  \square\neg x.$$

\tref{theta 2'} Let $a\in \O M$. Then
\begin{align*}
a \le \theta(x) 
&\iff a \le \Box\neg x & & \text{by \tref{theta 2}}\\
&\iff a \le \neg x && \text{because $a$ is open}\\
&\iff x \le \neg a \\
&\iff x \not\le a & & \text{by \cref{l: an atom is either in an open or its complement}}.
\end{align*}

\tref{theta 3} If $\theta(x)=\neg x$, then $\theta(x)$ is a coatom in $M$. By \tref{theta 2}, $\theta(x)$ is open, and hence $\theta(x)$ is also a coatom of $\O(M)$, so $\theta(x)$ is a $T_1$-prime.
Conversely, suppose $\theta(x)$ is a $T_1$-prime. By \cref{l: an atom is either in an open or its complement-2}, $\theta(x)$ is a coatom of $M$.  
By \tref{theta 2}, $x\nleq \theta(x)$, so
$x\vee \theta(x)=1$ because $\theta(x)$ is coatom of $M$. Therefore, $\neg\theta(x)\le x$, and hence $\neg\theta(x) = x$ since $\neg\theta(x) \ne 0$.
Thus, $\theta(x)=\neg x$. 

\tref{theta 4} By \tref{theta 3} and \tref{theta 2}, $\theta(x)$ is a $T_1$-prime iff $\neg x$ is open, which is equivalent to $x$ being a $T_1$-atom. 
\end{proof}

Let $M$ be an MT-algebra and $a \in \O M$. Recalling that $a^*$ denotes the pseudocomplement of $a$ in $\O M$, we have $a^*=\square \neg a$ (see, e.g., \cite[p.~18]{Esa19}). 

\begin{lemma}\label{l: formula with pseudocomplements}
For an MT-algebra $M$ and $x\in M$, 
\[
\bigvee \{a^*\mid x\leq a\in \O M\} =\bigvee \{a\in \O M\mid x\leq a^*\}.
\]
\end{lemma}
\begin{proof}
Let $u=\bigvee \{a^*\mid x\leq a\in \O M\}$ and $v=\bigvee \{a\in \O M\mid x\leq a^*\}$. We first show that $u\leq v$. Let $x\leq a\in\O M$. 
Then $x\leq a^{**}$, so $a^* \leq v$, giving that $u\le v$. For the reverse inequality, let $a\in \O M$ with $x\leq a^{*}$. Then $a^{**}\leq u$, so $a \le u$, and hence $v \le u$. 
\end{proof}

\begin{proposition}\label{p: theta restrict and corestrict to 1 and 2}
Let $M$ be a $T_0$-algebra. For $i\in \{1,2\}$, the map $\theta\colon\at M\to \spec \O M$ restricts and co-restricts to a homeomorphism 
$\theta_i\colon\at_i M\to \spec_i\O M$.
\end{proposition}

\begin{proof}
We first show that $\theta_i$ is a bijection. 
Since $M$ is a $T_0$-algebra, $\at M$ is a $T_0$-space, so $\theta$ is one-to-one by \cite[Prop.~4.10]{BR23}. Therefore,
the restriction of $\theta$ to $T_i$-atoms is one-to-one. 
By \cref{l: td atoms and covered primes}, 
every $T_i$-prime is $\theta(x)$ for some atom $x$. 
Thus, it suffices to show that for $x\in \at M$, 
\[
x\in \at_i M \iff \theta(x) \text{ is a $T_i$-prime}.
\]
For $i=1$, this follows from \cref{theta 4}. 
For $i=2$, note that $x\in \at M$ is a $T_2$-element iff $x = \bigwedge \{ \diamond a \mid x \le a \in \O M \}$ iff
\[\label{eq: formula for t2 atom}
\neg x= \bigvee \{ \square \neg a \mid x \le a \in \O M \} = \bigvee \{ a^* \mid x\leq a\in\O M\}. \tag{1}
\]
On the other hand, by \cref{char:T2-prime}, $\theta(x)$ is a $T_2$-prime iff $\theta(x)$ is a $T_1$-prime and 
$
\theta(x)=\bigvee \{a\in \O M\mid a \le \theta(x) \text{ and } a^*\nleq \theta(x)\}. 
$
The latter  
is equivalent to  
\[
\theta(x)=\bigvee \{a\in \O M\mid x \nleq a \text{ and } x\leq a^* \} 
\]
by \cref{theta 2'}. Since $x\ne 0$, from $x \le a^*$ it follows that $x \not\le a$. Therefore, $\theta(x)$ is a $T_2$-prime iff $\theta(x)$ is a $T_1$-prime and 
\[
\label{eq: formula for t2 prime}
\theta(x) = \bigvee \{a\in \O M\mid x\leq a^* \}. \tag{2}
\]
Since each $T_2$-atom is a $T_1$-atom and each $T_2$-prime is a $T_1$-prime, if $x$ is a $T_2$-atom or $\theta(x)$ is a $T_2$-prime, we have $\theta(x)=\neg x$ by \cref{theta 4}. Thus, \eqref{eq: formula for t2 atom} and \eqref{eq: formula for t2 prime} are equivalent by \cref{l: formula with pseudocomplements}.

Now we show that $\theta_i$ is a homeomorphism. 
A subset of $\at_i M$ is open iff it is of the form 
\[
\eta_i (a)=\{x\in \at_i M\mid x\leq a\}
\]
for some $a\in \O M$. Using Lemma \ref{theta 2'}, these are precisely the sets of the form 
\[
\{x\in \at_i M\mid a\nleq \theta_i(x)\}={\theta_i}^{-1}(\varphi_i(a)).
\]
Thus, $\eta_i(a) = {\theta_i}^{-1}(\varphi_i(a))$ and $\theta_i\eta_i(a) = \varphi_i(a)$ for each $a \in \O M$, so $\theta_i$ is both continuous and open, hence a homeomorphism.
\end{proof}

\begin{definition}
For $i \in \{D,1,2\}$, 
let $\KMTTi$ be the full subcategory of $\MT_i$ consisting of $T_0$-algebras. \label{def:KMTTi}
\end{definition}

We next prove that the functor $\O$ restricts to yield a functor $\KMTTi\to \Frm_i$, which restricts to an equivalence $\STiMT\to \TiSFrm$. For this 
we require the following lemma.

\begin{lemma}\label{l: theta and adjointness}
For an MT-morphism $f:M\to N$  and $x\in \at N$, 
\[
(\O f)_* (\theta (x))=\theta (f^* (x)).
\]
\end{lemma}
\begin{proof}
For $a\in \O M$, we have
\begin{align*}
a\leq \theta(f^*(x)) & \iff f^*(x)\nleq a & &\text{by \cref{theta 2'}}\\
&\iff x\nleq f(a) & &\text{by adjointness}\\
&\iff f(a)\leq \theta(x) & &\text{by \cref{theta 2'}}\\
& \iff \O f(a)\leq \theta(x)& &\text{by definition of $\O$}\\
& \iff a\leq (\O f)_*(\theta(x))& &\text{by adjointness. } \qedhere
\end{align*}

\end{proof}

\begin{theorem}
Let $i\in \{D,1,2\}$.   
\begin{enumerate}[cref=theorem]
\item \label{thm:O-restricts}
The functor $\O\colon\MT\to\Frm$ restricts to yield a well-defined functor $\O\colon\KMTTi\to \Frm_i$.
\item\label{thm:O-restricts-eqv}
It further restricts to yield an equivalence $\O \colon \STiMT\to \TiSFrm$.
\end{enumerate}
\end{theorem}

\begin{proof}
\tref{thm:O-restricts} It is immediate that it is well defined on objects. Let $M$ and $N$ be $T_0$-algebras, $f:M\to N$ a $T_i$-open-discrete morphism, and $a\in \spec_i \O N$. By \cref{l: td atoms and covered primes,p: theta restrict and corestrict to 1 and 2}, $a=\theta(x)$ for some $x\in \at_i N$. By \cref{l: theta and adjointness}, $(\O f)_*(a)=\theta(f^*(x))$. Since $f^*(x)\in \at_i M$ by assumption on $f$, we have $\theta(f^*(x))\in \spec_i \O M$ by \cref{l: td atoms and covered primes,p: theta restrict and corestrict to 1 and 2}. Therefore, $\O f$ is a $\FrmTi$-morphism. 

\tref{thm:O-restricts-eqv} 
Let $M$ be a spatial $T_i$-algebra. Then there exists some $T_i$-space $X$ such that $M \cong \P X$. Thus, $\O M$ is a $T_i$-spatial frame because $\O\P=\Omega$. Therefore, because $\O$ restricts to $\O \colon \KMTTi\to \Frm_i$ by \tref{thm:O-restricts}, it further restricts to $\O \colon \STiMT \to \TiSFrm$. We show that the latter is essentially surjective and fully faithful. To see essential surjectiveness, let $L$ be a $T_i$-spatial frame. Without loss of generality, $L = \Omega(X)$ for some $T_i$-space $X$. Then $\P X$ is a spatial $T_i$-algebra and $L \cong \Omega X = \O \P X$. By \cite[Thm.~5.8]{BR23}, $\O \colon \TiMT[0] \to \Frm$ is faithful, and hence its restriction is faithful. Finally, to see that it is full, let $M,N$ be spatial $T_i$-algebras and $h \colon \O M \to \O N$ a $T_i$-morphism. Since $M, N \in \STiMT$, $\at M=\at_i M$ and $\at N=\at_i N$. By \cref{l: td atoms and covered primes,p: theta restrict and corestrict to 1 and 2}, $
\theta_{i}^M\colon\at M\to\spec_i\O M$ and $\theta_{i}^N\colon\at N\to\spec_i\O N$ are homeomorphisms. 
Composing appropriately, we obtain a continuous map
$g \colon \at N\to\at M$ satisfying $
\theta_i^M \circ g = h_* \circ \theta_i^N$. 
For $u\in\O M$ and $y\in\at N$, \cref{theta 2'}
and adjointness yield
\begin{align*}
g(y)\le u
&\iff u\nleq\theta_i^M(g(y))\\
&\iff u\nleq h_*(\theta_i^N(y))\\
&\iff h(u)\nleq\theta_i^N(y)\\
&\iff y\le h(u).
\end{align*}
Therefore, $g(y) \in \eta_M(u)$ iff $y \in \eta_N(h(u))$.
Since $M$ and $N$ are spatial $\eta_M$ and $\eta_N$ are isomorphisms. Composing appropriately, we obtain an MT-morphism $f \colon M \to N$ such that $\eta_N \circ f = \P g \circ \eta_M$. For each $u \in \O M$,
\[
\eta_N(f(u)) = g^{-1}[\eta_M(u)]= \eta_N(h(u)),
\]
where the second equation holds because $g(y) \in \eta_M(u)$ iff $y \in \eta_N(h(u))$. Therefore, $\O f = h$ because $\eta_N$ is injective.
\end{proof}

\begin{remark}
For $i\in \{D,1,2\}$, composing the equivalence $\SFrmTi\cong \SMTdi$ of \cref{thm:O-restricts-eqv} with the equivalence $\SMTdi\cong \TiTop$ of \cref{natural adjunction for ti spaces} yields the dualities of \cref{BP-duality,t2-duality} between $T_i$-spatial frames and $T_i$-spaces. Thus, these dualities for frames can be proven via MT-algebras.
Additionally, we have $T_0$-duality for MT-algebras that has no analog in frames (note that \cref{natural adjunction for ti spaces} includes the case $i=0$).
\end{remark}

We conclude by showing how to relate 
the adjunctions $\P:\TiTop\leftrightarrows\KMTTi:\at_i$ and $\Omega:\TiTop\leftrightarrows \FrmTi:\spec_i$ using a notion of morphism between adjunctions, which we recall below (see \cite{KS74} or \cite[Exercise IV.7.4]{MacLane1971}). 

\begin{definition}
Let $\func F : \cat C \leftrightarrows \cat D : \func G$ be an adjunction with a unit  $\eta:\id_{\cat C}\to \func G \func F$ and a counit $\varepsilon:\func F\func G\to\id_{\cat D}$. A \emph{morphism} between $\func F : \cat C \leftrightarrows \cat D : \func G$ and another adjunction  $\func F' : \cat C' \leftrightarrows \cat D' : \func G'$ 
is a pair of functors
$\func K:\cat C\to \cat C'$ and $\func L:\cat D\to \cat D'$
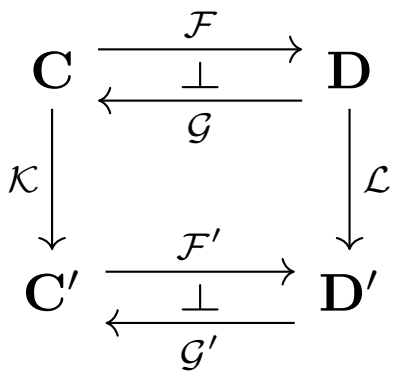
\begin{equation}\label{d: map of adjunctions}
\begin{tikzcd}[row sep=large,column sep=large]
\cat C
\ar[r,shift left=2,"\func F"]
\ar[d,"\func K"']
& \cat D
\ar[l,phantom,"\dashv"{rotate=-90,anchor=center}]
\ar[l,shift left=2,"\func G"]
\ar[d,"\func L"]
\\
\cat C '
\ar[r,shift left=2,"\func F'"]
& \cat D '
\ar[l,phantom,"\dashv"{rotate=-90,anchor=center}]
\ar[l,shift left=2,"\func G'"]
\end{tikzcd}
\tag{$\dagger$}
\end{equation}
together with natural transformations $\zeta:\func F'\func K\to \func L\func F$ and $\xi:\func K\func G\to \func G'\func L$ 
which are \emph{mates}: for every $D\in \cat D$, the following diagram commutes.
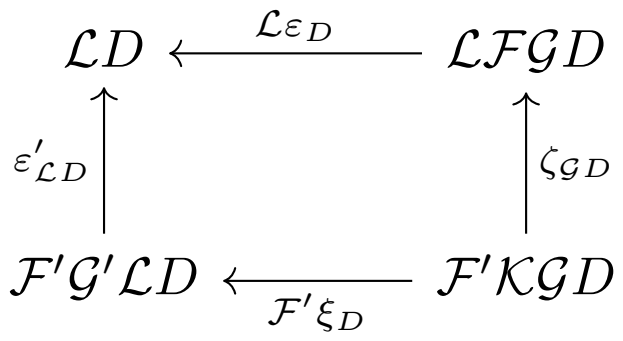
\begin{equation}\label{mate condition}
\begin{tikzcd}[row sep=large,column sep=large]
\func LD
& \func L\func F\func GD
\ar[l,"\func L\varepsilon_D"']
\\
\func F'\func G'\func LD
\ar[u,"\varepsilon'_{\func LD}"]
& \func F'\func K\func GD
\ar[l,"\func F'\xi_D"]
\ar[u,"\zeta_{\func GD}"']
\end{tikzcd}
\tag{$\ddagger$}
\end{equation}
\end{definition}

\begin{remark}
The above definition is expressed 
in the language of 2-categories in the foundational paper \cite{KS74}. Our definition 
is an adaptation of theirs into a language more suitable for our purposes.
In particular, we have chosen Diagram~\eqref{mate condition} among several equivalent ways of expressing the ``mate relation.'' 
We point out that the notion of two natural transformations being ``mates'' 
is first introduced in \cite{lin65} and \cite{mar65}.
\end{remark}

\begin{remark}
In the above definition, if both $\zeta$ and $\xi$ are natural isomorphisms, then 
Diagram~(\ref{d: map of adjunctions}) commutes in both the left and right adjoint directions, up to natural isomorphism.
\end{remark}

\begin{proposition}\label{p: thetai is nat iso}
Let $i\in \{D,1,2\}$.
\begin{enumerate}[cref=proposition]
\item 
For $M\in \KMTTi$, the maps $\theta_i \colon \at_i M\to \spec_i \O M$  determine a natural isomorphism $\theta_i:\at_i\cong \spec_i \O$. \label{thm: natural iso}
\item 
The following diagram commutes for each $M\in \KMTTi$:
\[
\begin{tikzcd}
\O M
\ar[r,"\O \eta_i"]
\ar[d,"\varphi_i"']
& \Omega \at_i M
\ar[dl,"\Omega\theta_i", <-]\\
\Omega \spec_i \O M.
\end{tikzcd}
\]
Furthermore, $\Omega \theta_i$ is an isomorphism.

\label{c: ti-spatial reflections coincide}
\end{enumerate}
\end{proposition}
\begin{proof}
\tref{thm: natural iso} By \cref{l: td atoms and covered primes,p: theta restrict and corestrict to 1 and 2}, $\theta_i \colon \at_i M \to \spec_i\O M$ is a homeomorphism for each $M\in \KMTTi$. 
To see this is a natural transformation, we consider the naturality square for an MT-morphism $f \colon N\to M$. In the following, $\theta^M_i$ and $\theta^N_i$ denote the maps $\theta_i$ relative to $M$ and $N$, respectively.
\[
\begin{tikzcd}
\at_i M
\ar[r,"\theta_i^M"]
\ar[d,"\at_i f"']
& \spec_i \O M
\ar[d,"\spec_i \O f"]\\
\at_i N
\ar[r,"\theta_i^N"']
& \spec_i \O N
\end{tikzcd}
\]
For $x\in \at_i M$ and $a\in \O N$, 
\begin{align*}
\theta_i^N(\at_i f(x)) &= \theta_i^N(f^*(x))& &\text{by \cref{r: ati concretely-1}}\\
&=(\O f)_*(\theta_i^M(x))& &\text{by \cref{l: theta and adjointness}}\\
& =\spec_i \O f(\theta_i^M(x))& &\text{by definition of $\spec_i$.}
\end{align*}
Thus, the square commutes.

\tref{c: ti-spatial reflections coincide} 
The diagram commutes by definitions of $\theta_i$ and $\eta_i$, using the equality $\O\P=\Omega$. The map $\Omega\theta_i$ is an isomorphism by \tref{thm: natural iso}.
\end{proof}

\begin{theorem}\label{thm:mates}
The 
functors $\id_{\TiTop}$ and $\O$,
together with the natural isomorphisms $\theta_i:\at_i\cong \spec_i \O$ and $\O \P=\Omega$, 
constitute
a morphism between adjunctions where both mates are natural isomorphisms.
\[
\begin{tikzcd}
\TiTop
\ar[r,shift left=2,"\P"]
\ar[d,equals]
& \KMTTi^{\op}
\ar[l,shift left=2,"\at_i"{below}]
\ar[l,phantom,"\dashv"{rotate=-90,anchor=center}]
\ar[d,"\O"]\\
\TiTop
\ar[r,shift left=2,"\Omega"]
& \FrmTi^{\op}
\ar[l,shift left=2,"\spec_i"{below}]
\ar[l,phantom,"\dashv"{rotate=-90,anchor=center}]
\end{tikzcd}
\]
In particular, the diagram above commutes, up to natural isomorphism, in both the left and right adjoint direction.
\end{theorem}
\begin{proof}
We claim that the natural isomorphism $\theta_i:\at_i\cong \spec_i \O$ from \cref{thm: natural iso} and the identity $\O \P=\Omega$ are mates. Diagram~(\ref{mate condition}), in this case, amounts to the following diagram in $\Frm$, for $M\in \KMTTi^{\op}$.
\[
\begin{tikzcd}
\O M
\ar[d,"\varphi_i^{\O M}"']
\ar[r,"\O \eta_i^{M}"]
& \O \P\at_i M
\ar[d,equal]
\\
\Omega \spec_i \O M
\ar[r,"\Omega(\theta_i)"]
& \Omega \at_i M
\end{tikzcd}
\]
Commutativity of this diagram is the content of \cref{c: ti-spatial reflections coincide}.
\end{proof}

For the reader's convenience, we conclude with three tables containing all the categories we have considered in this paper.  
In the first table, $i$ ranges over $0,D,1,2$ with the only exception of $\SobTi$, where $i$ ranges over $D,1,2$. In the second table, $i$ ranges over $D,1,2$ and in the third, over $0,D,1,2$.

\begin{table}[H]
\small
\centering
\begin{tabular}{llll}
\toprule
\textbf{Category} & \textbf{Objects} & \textbf{Morphisms} & \textbf{Definition} \\ \midrule
$\Top$ & Topological spaces & Continuous maps & \cref{def:Top}\\
$\Sob$ & Sober spaces & Continuous maps & \cref{def:Sob}\\
$\TiTop$ & $T_i$-spaces & Continuous maps & \ref{def:TiTop-D,1}, \ref{def:TiTop-2}, \ref{def:TiTop-0} \\
$\TopTi$ & Topological spaces & $T_i$-maps & \ref{def:TopTi-D,1,2}, \ref{def:TopTi-0}\\
$\SobTi$ & Sober spaces & $T_i$-maps & \ref{def:TopTi-D,1,2}
\\
$\LJSob$ & Locally Jacobson sober spaces & $T_D$-maps & \ref{def:LJSob} \\
$\JSob$ & Jacobson sober spaces & $T_1$-maps & \ref{def:JSob} \\
$\DiscTop$ & Discrete spaces & Continuous maps & \ref{def:DiscTop} \\
$\TopIso$ & Topological spaces & Open-discrete maps & \ref{def:TopIso} \\
\bottomrule
\end{tabular}
\caption{Categories of topological spaces }\label{tab:top-cats}
\end{table}

\begin{table}[H]
\small
\centering
\begin{tabular}{llll}
\toprule
\textbf{Category} & \textbf{Objects} & \textbf{Morphisms} & \textbf{Definition} \\ \midrule
\Frm & Frames & Frame homomorphisms & \cref{def:Frm}  \\
\SFrm & Spatial frames & Frame homomorphisms & \cref{def:SFrm} \\
$\FrmTi$ & Frames & $T_i$-morphisms & \ref{def:FrmTi-D,1}, \ref{def:FrmTi-2}\\
$\SFrmTi$ & Spatial frames & $T_i$-morphisms & \ref {def:SFrmTi} \\
$\TiSFrm$ & $T_i$-spatial frames & $T_i$-morphisms & \ref{def:TiSFrm-D,1}, \ref{def:TiSFrm-2} \\
\bottomrule
\end{tabular}
\caption{Categories of frames}\label{tab:frm-cats}
\end{table}

\begin{table}[H]
\small
\centering
\begin{tabular}{llll}
\toprule
\textbf{Category} 
& \textbf{Objects} & \textbf{Morphisms} & \textbf{Definition }\\ \midrule
\MT & MT-algebras & MT-morphisms & \ref{def:MT} \\
\SMT & Spatial MT-algebras & MT-morphisms & \cref{def:SMT} \\
$\TiMT$ & $T_i$-algebras & MT-morphisms & \ref{def:TiMT} \\
$\STiMT$ & Spatial $T_i$-algebras & MT-morphisms & \ref{def:STiMT} \\
\DiscMT & Discrete MT-algebras & MT-morphisms & \ref{def:DiscMT}\\ 
\DiscSMT & Spatial discrete MT-algebras & MT-morphisms & \ref{def:DiscSMT}\\ 
\MTd & MT-algebras & Open-discrete MT-morphisms & \ref{def:MTd} \\
\SMTd & Spatial MT-algebras &  Open-discrete MT-morphisms & \ref{def:SMTd} \\
$\MTdi$ & MT-algebras & $T_i$-open-discrete MT-morphisms & \ref{def:MTdi} \\ 
\SMTdi & Spatial MT-algebras &  $T_i$-open-discrete MT-morphisms & \ref{def:SMTdi}  \\
$\KMTTi$ & $T_0$-algebras & $T_i$-open-discrete MT-morphisms & \ref{def:KMTTi} \\
\bottomrule
\end{tabular}
\caption{Categories of MT-algebras}\label{table:MT-algebras}
\end{table}

\section*{AI declaration}

The authors declare that no generative artificial intelligence tools were used at any stage during the preparation, writing, or proofreading of this article.

\bibliography{refs}

\begin{thebibliography}{BRSWW25}

\bibitem[AG16]{AG16}
Massoud Amini and Nasser Golestani.
\newblock Discretization of topological spaces.
\newblock {\em Q. J. Math.}, 67(4):781--799, 2016.
\newblock \href {https://doi.org/10.1093/qmath/haw040} {\path{doi:10.1093/qmath/haw040}}.

\bibitem[Ale37]{Ale37}
Pavel~S. Alexandroff.
\newblock Diskrete {R}\"aume.
\newblock {\em Rec. Math. [Mat. Sbornik] N.S.}, 2(44)(3):501--519, 1937.

\bibitem[BP10]{BP10}
Banaschewski Banaschewski and Ale{\v s} Pultr.
\newblock Pointfree aspects of the {$T_D$} axiom of classical topology.
\newblock {\em Quaest. Math.}, 33(3):369--385, 2010.
\newblock \href {https://doi.org/10.2989/16073606.2010.507327} {\path{doi:10.2989/16073606.2010.507327}}.

\bibitem[BR23]{BR23}
Guram Bezhanishvili and Ranjitha Raviprakash.
\newblock Mc{K}insey-{T}arski algebras: an alternative pointfree approach to topology.
\newblock {\em Topology Appl.}, 339:Paper No. 108689, 2023.
\newblock \href {https://doi.org/10.1016/j.topol.2023.108689} {\path{doi:10.1016/j.topol.2023.108689}}.

\bibitem[BRSWW25]{BR+25}
Guram Bezhanishvili, Ranjitha Raviprakash, Anna~Laura Suarez, and Joanne Walters-Wayland.
\newblock The {F}unayama envelope as the {$T_D$}-hull of a frame.
\newblock {\em Theory Appl. Categ.}, 44:Paper No. 33, 1106--1147, 2025.

\bibitem[DP66]{DP66}
Clifford~H. Dowker and Dona Papert.
\newblock Quotient frames and subspaces.
\newblock {\em Proc. London Math. Soc. (3)}, 16:275--296, 1966.
\newblock \href {https://doi.org/10.1112/plms/s3-16.1.275} {\path{doi:10.1112/plms/s3-16.1.275}}.

\bibitem[DST19]{DST19}
Max Dickmann, Niels Schwartz, and Marcus Tressl.
\newblock {\em Spectral spaces}, volume~35 of {\em New Mathematical Monographs}.
\newblock Cambridge University Press, Cambridge, 2019.
\newblock \href {https://doi.org/10.1017/9781316543870} {\path{doi:10.1017/9781316543870}}.

\bibitem[Esa19]{Esa19}
Leo Esakia.
\newblock {\em Heyting algebras}, volume~50 of {\em Trends in Logic---Studia Logica Library}.
\newblock Springer, Cham, 2019.
\newblock Edited by G. Bezhanishvili and W. H. Holliday. Translated from the Russian by A. Evseev.
\newblock \href {https://doi.org/10.1007/978-3-030-12096-2} {\path{doi:10.1007/978-3-030-12096-2}}.

\bibitem[Fau94]{Fau94}
Claude-Alain Faure.
\newblock Categories of closure spaces and corresponding lattices.
\newblock {\em Cahiers Topologie G\'eom. Diff\'erentielle Cat\'eg.}, 35(4):309--319, 1994.

\bibitem[FGS08]{FGS08}
Andreas Foroutan, Maximilian Ganster, and Markus Steiner.
\newblock The {$\theta$}-topology---some basic questions.
\newblock {\em Questions Answers Gen. Topology}, 26(2):59--66, 2008.

\bibitem[GD71]{GD71}
Alexander Grothendieck and Jean~A. Dieudonn\'e.
\newblock {\em \'El\'ements de g\'eom\'etrie alg\'ebrique. {I}}, volume 166 of {\em Grundlehren der mathematischen Wissenschaften [Fundamental Principles of Mathematical Sciences]}.
\newblock Springer-Verlag, Berlin, 1971.

\bibitem[GL13]{GL13}
Jean Goubault-Larrecq.
\newblock {\em Non-{H}ausdorff topology and domain theory}, volume~22 of {\em New Mathematical Monographs}.
\newblock Cambridge University Press, Cambridge, 2013.
\newblock \href {https://doi.org/10.1017/CBO9781139524438} {\path{doi:10.1017/CBO9781139524438}}.

\bibitem[Her68]{Her68}
Horst Herrlich.
\newblock {\em Topologische {R}eflexionen und {C}oreflexionen}, volume No. 78 of {\em Lecture Notes in Mathematics}.
\newblock Springer-Verlag, Berlin-New York, 1968.
\newblock \href {https://doi.org/10.1007/BFb0074312} {\path{doi:10.1007/BFb0074312}}.

\bibitem[Hof79]{Hof79}
Rudolf-E. Hoffmann.
\newblock On the sobrification remainder {$\sp{s}X-X$}.
\newblock {\em Pacific J. Math.}, 83(1):145--156, 1979.
\newblock \href {https://doi.org/0.2140/pjm.1979.83.145} {\path{doi:0.2140/pjm.1979.83.145}}.

\bibitem[KL09]{KL09}
Klaus Keimel and Jimmie~D. Lawson.
\newblock D-completions and the {$d$}-topology.
\newblock {\em Ann. Pure Appl. Logic}, 159(3):292--306, 2009.
\newblock \href {https://doi.org/10.1016/j.apal.2008.06.019} {\path{doi:10.1016/j.apal.2008.06.019}}.

\bibitem[KS74]{KS74}
G.~Maxwell Kelly and Ross~H. Street.
\newblock Review of the elements of {$2$}-categories.
\newblock In {\em Category {S}eminar ({P}roc. {S}em., {S}ydney, 1972/1973)}, volume 420 of {\em Lecture Notes in Math.}, pages 75--103. Springer, Berlin-New York, 1974.
\newblock \href {https://doi.org/10.1007/BFb0063101} {\path{doi:10.1007/BFb0063101}}.

\bibitem[Lin65]{lin65}
Fred E.~J. Linton.
\newblock Autonomouns categories and duality of functors.
\newblock {\em J. Algebra}, 2:315--349, 1965.
\newblock \href {https://doi.org/10.1016/0021-8693(65)90013-X} {\path{doi:10.1016/0021-8693(65)90013-X}}.

\bibitem[Mar65]{mar65}
Jean-Marie Maranda.
\newblock Formal categories.
\newblock {\em Can. J. Math.}, 17:758--801, 1965.
\newblock \href {https://doi.org/10.4153/CJM-1965-076-0} {\path{doi:10.4153/CJM-1965-076-0}}.

\bibitem[Mar20]{Mar20}
Yoshihiro Maruyama.
\newblock Topological duality via maximal spectrum functor.
\newblock {\em Comm. Algebra}, 48(6):2616--2623, 2020.
\newblock \href {https://doi.org/10.1080/00927872.2020.1721520} {\path{doi:10.1080/00927872.2020.1721520}}.

\bibitem[ML71]{MacLane1971}
Saunders Mac~Lane.
\newblock {\em Categories for the Working Mathematician}, volume~5 of {\em Graduate Texts in Mathematics}.
\newblock Springer-Verlag, New York, 1971.
\newblock \href {https://doi.org/10.1007/978-1-4612-9839-7} {\path{doi:10.1007/978-1-4612-9839-7}}.

\bibitem[Pap60]{Pap60}
Seymour~A. Papert.
\newblock {\em The lattices of logic and topology}.
\newblock PhD thesis, University of Cambridge, 1960.

\bibitem[PP12]{PP12}
Jorge Picado and Ale{\v s} Pultr.
\newblock {\em Frames and locales}.
\newblock Frontiers in Mathematics. Birkh\"{a}user/Springer Basel AG, Basel, 2012.
\newblock \href {https://doi.org/10.1007/978-3-0348-0154-6} {\path{doi:10.1007/978-3-0348-0154-6}}.

\bibitem[PP21]{PP21}
Jorge Picado and Aleš Pultr.
\newblock {\em Separation in point-free topology}.
\newblock Birkh\"auser/Springer, Cham, 2021.
\newblock \href {https://doi.org/10.1007/978-3-030-53479-0} {\path{doi:10.1007/978-3-030-53479-0}}.

\bibitem[PT01]{PT01}
Ale{\v s} Pultr and Anna Tozzi.
\newblock A note on reconstruction of spaces and maps from lattice data.
\newblock {\em Quaest. Math.}, 24(1):55--63, 2001.
\newblock \href {https://doi.org/10.1080/16073606.2001.9639773} {\path{doi:10.1080/16073606.2001.9639773}}.

\bibitem[Rie16]{Rie16}
Emily Riehl.
\newblock {\em Category theory in context}.
\newblock Aurora Dover Modern Math Originals. Dover Publications, Inc., Mineola, NY, 2016.

\bibitem[RS63]{RS63}
Helena Rasiowa and Roman Sikorski.
\newblock {\em The mathematics of metamathematics}, volume~41 of {\em Monogr. Mat.}
\newblock Panstwowe Wydawnictwo Naukowe, Warszawa, 1963.

\bibitem[Sal84]{Sal84}
Sergio Salbany.
\newblock A bitopological view of topology and order.
\newblock In {\em Categorical topology ({T}oledo, {O}hio, 1983)}, volume~5 of {\em Sigma Ser. Pure Math.}, pages 481--504. Heldermann, Berlin, 1984.

\bibitem[Sim80]{sim80}
Harold Simmons.
\newblock Spaces with {B}oolean assemblies.
\newblock {\em Colloq. Math.}, 43(1):23--39, 1980.
\newblock \href {https://doi.org/10.4064/cm-43-1-23-39} {\path{doi:10.4064/cm-43-1-23-39}}.

\bibitem[Sku69]{Sku69}
Ladislav Skula.
\newblock On a reflective subcategory of the category of all topological spaces.
\newblock {\em Trans. Amer. Math. Soc.}, 142:37--41, 1969.
\newblock \href {https://doi.org/10.2307/1995343} {\path{doi:10.2307/1995343}}.

\bibitem[SS78]{SS78}
Lynn~A. Steen and J.~Arthur Seebach, Jr.
\newblock {\em Counterexamples in topology}.
\newblock Springer-Verlag, New York-Heidelberg, second edition, 1978.
\newblock \href {https://doi.org/10.1007/978-1-4612-6290-9} {\path{doi:10.1007/978-1-4612-6290-9}}.

\bibitem[Vel66]{Vel66}
Nikolay~V. Veli{\v c}ko.
\newblock {$H$}-closed topological spaces.
\newblock {\em Mat. Sb. (N.S.)}, 70(112):98--112, 1966.
\newblock \href {https://doi.org/10.1007/BF02196476} {\path{doi:10.1007/BF02196476}}.

\bibitem[Wil70]{Wil70}
Stephen Willard.
\newblock {\em General topology}.
\newblock Addison-Wesley Publishing Co., Reading, Mass.-London-Don Mills, Ont., 1970.

\end{thebibliography}
\bibliographystyle{alphaurl}

\end{document}